\documentclass[12pt]{amsart}

\usepackage{amsfonts, amsthm, amsmath}

\usepackage{rotating}

\usepackage{tikz }  

\usepackage{graphics}

\usepackage{amssymb}

\usepackage{amscd}

\usepackage[latin2]{inputenc}

\usepackage{t1enc}

\usepackage[mathscr]{eucal}

\usepackage{indentfirst}

\usepackage{graphicx}

\usepackage{graphics}

\usepackage{pict2e}

\usepackage{mathrsfs}

\usepackage{enumerate}
\usepackage[pagebackref]{hyperref}
\usepackage{cite}
\usepackage{color}
\usepackage{epic}
\usepackage{hyperref} 
\usepackage{framed}
\usepackage{mathabx}
\usepackage{booktabs}
\usepackage{makecell}
\newcolumntype{V}{!{\vrule width 2pt}}

\numberwithin{equation}{section}
\theoremstyle{plain}

\newtheorem{theorem}{Theorem}[section]

\newtheorem{coro}[theorem]{Corollary}

\newtheorem{proposition}[theorem]{Proposition}

\theoremstyle{definition}

\newtheorem{Def}[theorem]{Definition}

\newtheorem{conj}[theorem]{Conjecture}

\newtheorem{remark}[theorem]{Remark}

\newtheorem{?}[theorem]{Problem}

\renewcommand{\backref}[1]{}

\def\des{\mathsf{des}}

\def\iar{\mathsf{iar}}

\def\comp{\mathsf{comp}}

\def\st{\mathsf{st}}

\def\DESB{\mathrm{DESB}}

\def\DESB{\mathrm{DESB}}
\newcommand{\DT}{\mathfrak{DT}}
\def\iop{\mathsf{iop}}
\def\top{\mathsf{top}}
\def\riop{\mathsf{riop}}
\def\rtop{\mathsf{rtop}}
\def\pop{\mathsf{pop}}
\def\lop{\mathsf{lop}}
\def\rpop{\mathsf{rpop}}
\def\rlop{\mathsf{rlop}}

\def\omi{\mathsf{omi}}

\makeatletter
\@namedef{subjclassname@2020}{%
  \textup{MSC2020}}
\makeatother

\begin{document}
\begin{sloppypar}
	
\title{Equidistribution of Statistics on Di-sk Trees}


\author[Yue Dong]{Yue Dong$^1$}
\address{$^1$School of Mathematical Sciences,
Qufu Normal University,273165 Qufu, P. R. China}
\email{dongyue0810@163.com}

\author[Lily Li Liu]{Lily Li Liu$^1$}
\address{$^1$School of Mathematical Sciences,
Qufu Normal University,273165 Qufu, P. R. China}
\email{liulily@qfnu.edu.cn}

\author[Y. Sun]{Yue Sun$^2$}
\address{
$^2$Beijing Hepingjie No.1 Middle School,
100013 Beijing, P. R. China}
\email{sunyuecup@sina.com}

\author[Feng Zhao]{Feng Zhao$^3$}
\address{
$^3$College of Mathematics and Information Science,
Hebei Normal University, 
050024 Shijiazhuang, P.R. China}
\email{zhaofeng@hebtu.edu.cn}

\author[Tongyuan Zhao]{Tongyuan Zhao$^{4,*}$}
\address{
$^4$College of Sciences,
China University of Petroleum,
102249 Beijing, P. R. China}
\email{zhaotongyuan@cup.edu.cn}

\thanks{$^*$ Corresponding author.}
\thanks{Liu is supported
by the National Natural Science Foundation of China (No. 12371330).}



\begin{abstract}
Separable permutations form a classical pattern avoiding permutation class and are in bijection with di-sk trees. Various related statistics have been extensively studied. In particular, Fu, Lin and Wang established the equidistribution of two quintuples of statistics on separable permutations and further conjectured three equidistributions involving tree traversal statistics on di-sk trees.
In this paper, using the classical bijection between plane trees and binary trees together with mirror reflection on plane trees, we obtain two involutions on di-sk trees, thereby providing combinatorial proofs of the three equidistributions. We also obtain algebraic proofs using multivariate generating functions.

\end{abstract}
\maketitle
\section{Introduction}
Let $S_n$ be the symmetric group of all permutations over $[n] = \{1, 2,\dots, n\}.$
For a permutation $\pi=\pi_1\pi_2\cdots\pi_n\in S_n$, an index $i$ ($1 \le i \le n-1$) is said to be a \emph{descent} of $\pi$ if $\pi_i>\pi_{i+1}$ and we call $\pi_{i+1}$ a \emph{descent bottom}. 
Let
\[
\begin{aligned}
\mathrm{DES}(\pi)&=\{i\in[n-1]:\pi_i>\pi_{i+1}\}, \\ \mathrm{DESB}(\pi)&=\{\pi_{i+1}: i\in \mathrm{DES}(\pi)\}
\end{aligned}
 \]
be the descent set and the set of descent bottoms, respectively. Define
\[
\mathrm{des}(\pi)=|\mathrm{DES}(\pi)|,\qquad
\mathrm{iar}(\pi)=\min(\mathrm{DES}(\pi)\cup\{n\}).
\]
Thus, $\mathrm{iar}(\pi)$ is the length of the initial ascending run of $\pi$.

A permutation $\pi \in S_n$ is said to $avoid$ a permutation (or a pattern) $\sigma
\in S_k,\,k\leqslant n,$ if there exists no subsequence of $\pi$ that is order isomorphic
to $\sigma$. 
The permutations that avoid both the patterns 2413 and 3142 are called \emph{separable permutations}. Separable permutations first arose in the work of Avis and Newborn \cite{Avis} and were named by Bose, Buss and Lubiw \cite{Bose}, who also introduced the associated separating trees. West \cite{West} proved that separable permutations of length $n$ are enumerated by the $(n-1)$th large Schr\"oder number, using generating trees. The reader is referred to \cite{Kremer,Shapiro,ShapiroSu,EC1} for further results on the large Schr\"oder numbers and related permutation classes. 
Lin and Kim \cite{Kim} investigated refined equidistributions among Schr\"oder permutation classes and characterized the classes avoiding two patterns of length four that have the same descent distribution as separable permutations.
Further related studies of separable permutations and permutation classes can be found in \cite{Albert,Albert2,Brignall,Ghys,Ibarra,Kit2011}.

Separable permutations can also be generated by two elementary operations, called direct sum and skew sum of permutations. The \emph{direct sum} $\pi\oplus\sigma$ and the
\emph{skew sum} $\pi\ominus\sigma$, of $\pi \in S_k$ and $\sigma\in S_l$, are permutations
in $S_{k+l}$ defined respectively as
\begin{equation*}
	(\pi\oplus\sigma)_i=\left\{
	\begin{array}{rcl}
		&\pi_i, & {1\leqslant i \leqslant k;}\\
		&\sigma_{i-k}+k, & {k+1\leqslant i\leqslant k+l;}
	\end{array} \right.
\end{equation*}
and 
\begin{equation*}
	(\pi\ominus\sigma)_i=\left\{
	\begin{array}{rcl}
		&\pi_i+l, & {1\leqslant i \leqslant k;}\\
		&\sigma_{i-k}, & {k+1\leqslant i\leqslant k+l.}
	\end{array} \right.
\end{equation*}
For instance, we have $132\oplus21 = 13254$ and $132\ominus21 =35421.$ The following characterization of separable permutations is folkloric (see \cite[p. 57--58]{Kit2011}) in pattern avoidance.
\begin{proposition}
A permutation is separable if and only if it can be built from the permutation $1$ by applying the operations $\oplus$ and $\ominus$ repeatedly.
\end{proposition}

The tree representations of separable permutations can be traced back to the work of Shapiro and Stephens \cite{Shapiro} and Bose, Buss and Lubiw \cite{Bose}. From the viewpoint of substitution decomposition, separable permutations are precisely those whose decomposition trees have only $\oplus$- and $\ominus$-labeled internal nodes \cite{Albert,Brignall,Vatter}. A canonical binary representation of these decomposition trees is given by di-sk trees, as defined by Fu, Lin and Zeng \cite{Zeng}.

\begin{Def}
A di-sk tree is a rooted binary tree whose nodes are labeled by $\oplus$ or $\ominus$, and no node has the same label as its right child. 
\end{Def}

The set of all di-sk trees with $n-1$ nodes is denoted by $\mathfrak{DT}_n$ and the trees considered in this paper will all be di-sk trees.  
For a di-sk tree $T$, we use $\st{_1} \sim_S \st{_2}$ to indicate that the two statistics $\st{_1}$ and $\st{_2}$ are equidistributed over the set $S$ and we simply write $\st{_1} \sim \st{_2}$ when the set $S$ is clear from the context.

\begin{figure}[!htbp]
	\begin{tikzpicture}[scale=0.3]
		\node at (2.5,19.5) {$\bullet$};
		\node at (4.5,21.5) {$\circ$};
		\node at (6.5,23.5) {$\bullet$};
		\node at (2.5,15.5) {$\bullet$};
		\node at (4.5,17.5) {$\circ$};
		\node at (6.5,19.5) {$\circ$};
		\node at (8.5,21.5) {$\circ$};
		\node at (8.5,17.5) {$\bullet$};
		\node at (10.5,19.5) {$\bullet$};
		\draw[-] (2.7,19.7) to (4.33,21.33);
		\draw[-] (4.7,21.7) to (6.33,23.33);
		\draw[-] (2.7,15.7) to (4.33,17.33);
		\draw[-] (6.7,19.7) to (8.33,21.33);
		\draw[-] (2.67,19.33) to (4.3,17.7);
		\draw[-] (6.67,23.33) to (8.3,21.7);
		\draw[-] (6.67,19.33) to (8.3,17.7);
		\draw[-] (8.67,21.33) to (10.3,19.7);
		\node at (2,20.5) {$1$};
		\node at (2,16.5) {$2$};
		\node at (4.5,18.7) {$3$};
		\node at (4,22.5) {$4$};
		\node at (6,24.5) {$5$};
		\node at (6.5,20.7) {$6$};
		\node at (9,18.5) {$7$};
		\node at (9,22.5) {$8$};
		\node at (11,20.5) {$9$};
		
		\node at (6.5,14) {$\iop(T)=2$};

		\node at (14.5,19.5) {$\bullet$};
		\node at (16.5,21.5) {$\circ$};
		\node at (18.5,23.5) {$\bullet$};
		\node at (14.5,15.5) {$\bullet$};
		\node at (16.5,17.5) {$\circ$};
		\node at (18.5,19.5) {$\circ$};
		\node at (20.5,21.5) {$\circ$};
		\node at (20.5,17.5) {$\bullet$};
		\node at (22.5,19.5) {$\bullet$};
		\draw[-] (14.7,19.7) to (16.33,21.33);
		\draw[-] (16.7,21.7) to (18.33,23.33);
		\draw[-] (14.7,15.7) to (16.33,17.33);
		\draw[-] (18.7,19.7) to (20.33,21.33);
		\draw[-] (14.67,19.33) to (16.3,17.7);
		\draw[-] (18.67,23.33) to (20.3,21.7);
		\draw[-] (18.67,19.33) to (20.3,17.7);
		\draw[-] (20.67,21.33) to (22.3,19.7);
		\node at (14,20.5) {$9$};
		\node at (14,16.5) {$8$};
		\node at (16.5,18.7) {$7$};
		\node at (16,22.5) {$6$};
		\node at (18,24.5) {$5$};
		\node at (18.5,20.7) {$4$};
		\node at (21,18.5) {$3$};
		\node at (21,22.5) {$2$};
		\node at (23,20.5) {$1$};
		
		\node at (18.5,14) {$\riop(T)=1$};

		\node at (26.5,19.5) {$\bullet$};
		\node at (28.5,21.5) {$\circ$};
		\node at (30.5,23.5) {$\bullet$};
		\node at (26.5,15.5) {$\bullet$};
		\node at (28.5,17.5) {$\circ$};
		\node at (30.5,19.5) {$\circ$};
		\node at (32.5,21.5) {$\circ$};
		\node at (32.5,17.5) {$\bullet$};
		\node at (34.5,19.5) {$\bullet$};
		\draw[-] (26.7,19.7) to (28.33,21.33);
		\draw[-] (28.7,21.7) to (30.33,23.33);
		\draw[-] (26.7,15.7) to (28.33,17.33);
		\draw[-] (30.7,19.7) to (32.33,21.33);
		\draw[-] (26.67,19.33) to (28.3,17.7);
		\draw[-] (30.67,23.33) to (32.3,21.7);
		\draw[-] (30.67,19.33) to (32.3,17.7);
		\draw[-] (32.67,21.33) to (34.3,19.7);
		\node at (26,20.5) {$3$};
		\node at (26,16.5) {$5$};
		\node at (28.5,18.7) {$4$};
		\node at (28,22.5) {$2$};
		\node at (30,24.5) {$1$};
		\node at (30.5,20.7) {$7$};
		\node at (33,18.5) {$8$};
		\node at (33,22.5) {$6$};
		\node at (35,20.5) {$9$};
		
		\node at (30.5,14) {$\top(T)=1$};
		
		\node at (38.5,19.5) {$\bullet$};
		\node at (40.5,21.5) {$\circ$};
		\node at (42.5,23.5) {$\bullet$};
		\node at (38.5,15.5) {$\bullet$};
		\node at (40.5,17.5) {$\circ$};
		\node at (42.5,19.5) {$\circ$};
		\node at (44.5,21.5) {$\circ$};
		\node at (44.5,17.5) {$\bullet$};
		\node at (46.5,19.5) {$\bullet$};
		\draw[-] (38.7,19.7) to (40.33,21.33);
		\draw[-] (40.7,21.7) to (42.33,23.33);
		\draw[-] (38.7,15.7) to (40.33,17.33);
		\draw[-] (42.7,19.7) to (44.33,21.33);
		\draw[-] (38.67,19.33) to (40.3,17.7);
		\draw[-] (42.67,23.33) to (44.3,21.7);
		\draw[-] (42.67,19.33) to (44.3,17.7);
		\draw[-] (44.67,21.33) to (46.3,19.7);
		\node at (38,20.5) {$7$};
		\node at (38,16.5) {$9$};
		\node at (40.5,18.7) {$8$};
		\node at (40,22.5) {$6$};
		\node at (42,24.5) {$1$};
		\node at (42.5,20.7) {$4$};
		\node at (45,18.5) {$5$};
		\node at (45,22.5) {$2$};
		\node at (47,20.5) {$3$};
		
		\node at (42.5,14) {$\rtop(T)=1$};
		

		\node at (2.5,6.5) {$\bullet$};
		\node at (4.5,8.5) {$\circ$};
		\node at (6.5,10.5) {$\bullet$};
		\node at (2.5,2.5) {$\bullet$};
 		\node at (4.5,4.5) {$\circ$};
		\node at (6.5,6.5) {$\circ$};
		\node at (8.5,8.5) {$\circ$};
		\node at (8.5,4.5) {$\bullet$};
		\node at (10.5,6.5) {$\bullet$};
		\draw[-] (2.7,6.7) to (4.33,8.33);
		\draw[-] (4.7,8.7) to (6.33,10.33);
		\draw[-] (2.7,2.7) to (4.33,4.33);
		\draw[-] (6.7,6.7) to (8.33,8.33);
		\draw[-] (2.67,6.33) to (4.3,4.7);
		\draw[-] (6.67,10.33) to (8.3,8.7);
		\draw[-] (6.67,6.33) to (8.3,4.7);
		\draw[-] (8.67,8.33) to (10.3,6.7);
		\node at (2,7.5) {$3$};
		\node at (2,3.5) {$1$};
		\node at (4.5,5.7) {$2$};
		\node at (4,9.5) {$4$};
		\node at (6,11.5) {$9$};
		\node at (6.5,7.7) {$6$};
		\node at (9,5.5) {$5$};
		\node at (9,9.5) {$8$};
		\node at (11,7.5) {$7$};
		
		\node at (6.5,1) {$\pop(T)=1$};

		\node at (14.5,6.5) {$\bullet$};
		\node at (16.5,8.5) {$\circ$};
		\node at (18.5,10.5) {$\bullet$};
		\node at (14.5,2.5) {$\bullet$};
		\node at (16.5,4.5) {$\circ$};
		\node at (18.5,6.5) {$\circ$};
		\node at (20.5,8.5) {$\circ$};
		\node at (20.5,4.5) {$\bullet$};
		\node at (22.5,6.5) {$\bullet$};
		\draw[-] (14.7,6.7) to (16.33,8.33);
		\draw[-] (16.7,8.7) to (18.33,10.33);
		\draw[-] (14.7,2.7) to (16.33,4.33);
		\draw[-] (18.7,6.7) to (20.33,8.33);
		\draw[-] (14.67,6.33) to (16.3,4.7);
		\draw[-] (18.67,10.33) to (20.3,8.7);
		\draw[-] (18.67,6.33) to (20.3,4.7);
		\draw[-] (20.67,8.33) to (22.3,6.7);
		\node at (14,7.5) {$7$};
		\node at (14,3.5) {$5$};
		\node at (16.5,5.7) {$6$};
		\node at (16,9.5) {$8$};
		\node at (18,11.5) {$9$};
		\node at (18.5,7.7) {$3$};
		\node at (21,5.5) {$2$};
		\node at (21,9.5) {$4$};
		\node at (23,7.5) {$1$};
		
		\node at (18.5,1) {$\rpop(T)=2$};

		\node at (26.5,6.5) {$\bullet$};
		\node at (28.5,8.5) {$\circ$};
		\node at (30.5,10.5) {$\bullet$};
		\node at (26.5,2.5) {$\bullet$};
		\node at (28.5,4.5) {$\circ$};
		\node at (30.5,6.5) {$\circ$};
		\node at (32.5,8.5) {$\circ$};
		\node at (32.5,4.5) {$\bullet$};
		\node at (34.5,6.5) {$\bullet$};
		\draw[-] (26.7,6.7) to (28.33,8.33);
		\draw[-] (28.7,8.7) to (30.33,10.33);
		\draw[-] (26.7,2.7) to (28.33,4.33);
		\draw[-] (30.7,6.7) to (32.33,8.33);
		\draw[-] (26.67,6.33) to (28.3,4.7);
		\draw[-] (30.67,10.33) to (32.3,8.7);
		\draw[-] (30.67,6.33) to (32.3,4.7);
		\draw[-] (32.67,8.33) to (34.3,6.7);
		\node at (26,7.5) {$4$};
		\node at (26,3.5) {$9$};
		\node at (28.5,5.7) {$7$};
		\node at (28,9.5) {$2$};
		\node at (30,11.5) {$1$};
		\node at (30.5,7.7) {$5$};
		\node at (33,5.5) {$8$};
		\node at (33,9.5) {$3$};
		\node at (35,7.5) {$6$};
		
		\node at (30.5,1) {$\lop(T)=1$};
		
		\node at (38.5,6.5) {$\bullet$};
		\node at (40.5,8.5) {$\circ$};
		\node at (42.5,10.5) {$\bullet$};
		\node at (38.5,2.5) {$\bullet$};
		\node at (40.5,4.5) {$\circ$};
		\node at (42.5,6.5) {$\circ$};
		\node at (44.5,8.5) {$\circ$};
		\node at (44.5,4.5) {$\bullet$};
		\node at (46.5,6.5) {$\bullet$};
		\draw[-] (38.7,6.7) to (40.33,8.33);
		\draw[-] (40.7,8.7) to (42.33,10.33);
		\draw[-] (38.7,2.7) to (40.33,4.33);
		\draw[-] (42.7,6.7) to (44.33,8.33);
		\draw[-] (38.67,6.33) to (40.3,4.7);
		\draw[-] (42.67,10.33) to (44.3,8.7);
		\draw[-] (42.67,6.33) to (44.3,4.7);
		\draw[-] (44.67,8.33) to (46.3,6.7);
		\node at (38,7.5) {$6$};
		\node at (38,3.5) {$9$};
		\node at (40.5,5.7) {$8$};
		\node at (40,9.5) {$3$};
		\node at (42,11.5) {$1$};
		\node at (42.5,7.7) {$5$};
		\node at (45,5.5) {$7$};
		\node at (45,9.5) {$2$};
		\node at (47,7.5) {$4$};
		
		\node at (42.5,1) {$\rlop(T)=1$};
	\end{tikzpicture}
	\caption{Eight types of traversal for a di-sk tree $T$ and their associated statistics. Solid (resp. hollow) circles represent $\oplus$-nodes (resp. $\ominus$-nodes) for simplicity.}
	\label{8traversal}
\end{figure}
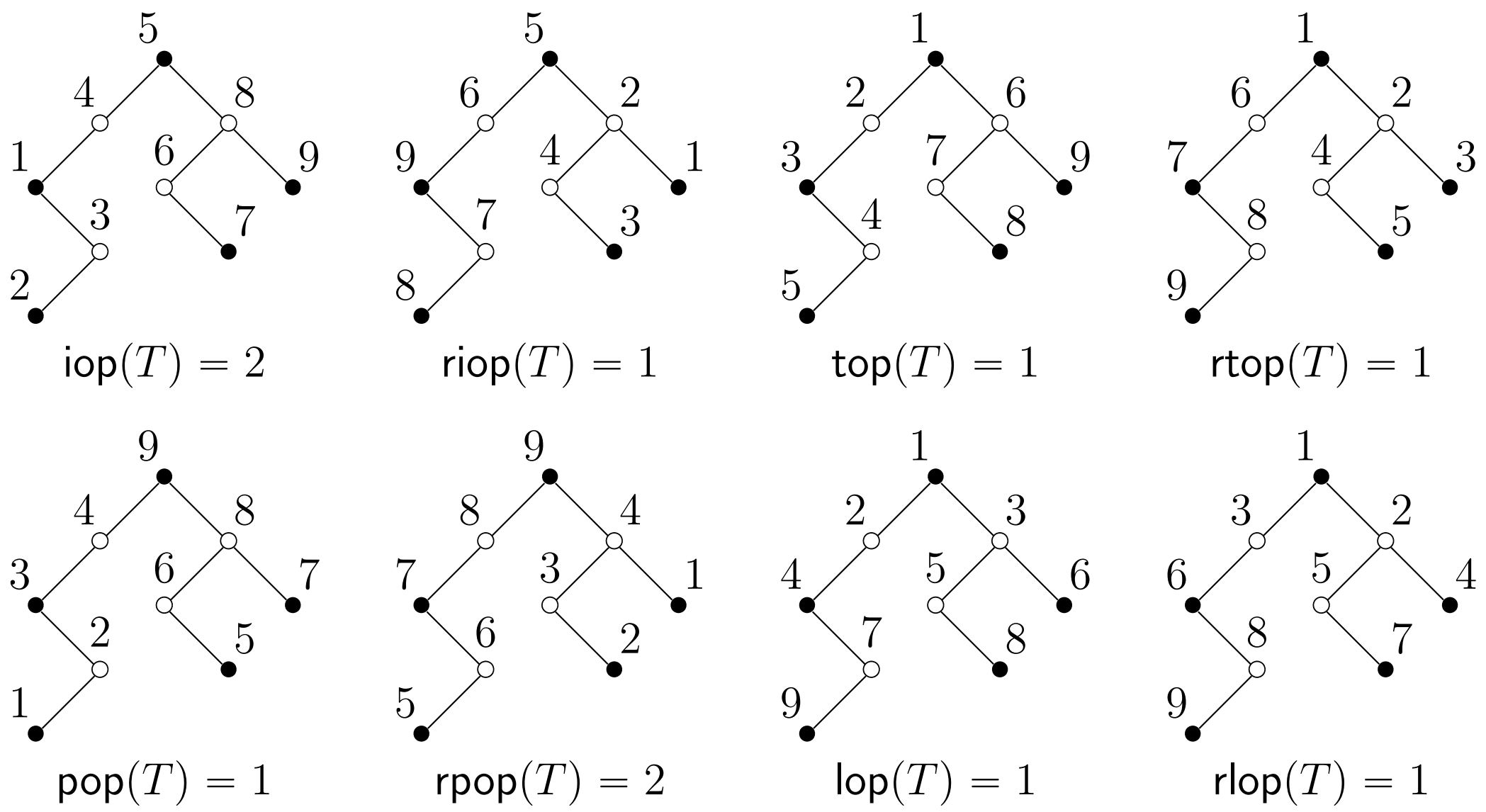

The bijection $\eta$ between separable permutations and di-sk trees is essentially due to Shapiro and Stephens \cite{Shapiro}.
Fu, Lin and Zeng \cite{Zeng} proved that under the bijection $\eta$, a position $i$ is a descent of $\pi$ if and only if the $i$-th node of $\eta(\pi)$ is labeled $\ominus$ by \emph{inorder} (i.e. starting with the root node, we recursively traverse the left subtree to the parent then to the right subtree, see the first tree in Fig. ~\ref{8traversal}). This established a correspondence between descents of separable permutations and $\ominus$-nodes in the inorder traversal of the associated di-sk trees, and yields
\[
\des(\pi)=\omi(\eta(\pi)),\qquad
\iar(\pi)-1=\iop(\eta(\pi)),
\]
where $\omi(T)$ is the number of $\ominus$-nodes and $\iop(T)$ is the number of initial $\oplus$-nodes in the inorder traversal of $T$.

Let $\comp(\pi)$ denote the number of components in the maximal direct sum decomposition of $\pi$.
Fu, Lin and Wang \cite{comtet} further showed that
\[
\comp(\pi)-1=\top(\eta(\pi)),
\]
where $\top(T)$ is the number of initial $\oplus$-nodes in the preorder traversal of $T$. They also constructed an involution on separable permutations that exchanges $\iar$ and $\comp$ while preserving three set-valued statistics including $\DESB(\pi)$. In particular, this yields
\[
(\omi,\iop,\top)\sim(\omi,\top,\iop)
\]
over $\mathfrak{DT}_n$.

Motivated by these results, Fu, Lin and Wang \cite{comtet} further investigated the distributions of the numbers of initial $\oplus$-nodes under eight types of tree traversals (see Table~\ref{eight-tree-tra}). The first six are depth-first traversals, while the last two are breadth-first traversals. 

\begin{table}[htbp]
    \resizebox{\textwidth}{15mm}{
	\begin{tabular}{|c||c|c|c|c|}
		\hline
		Name & inorder & right inorder & preorder & right preorder \\
		\hline
		Rule & Left--Root--Right & Right--Root--Left & Root--Left--Right & Root--Right--Left \\
		\hline
		Stat & $\iop(T)$ & $\riop(T)$ & $\top(T)$ & $\rtop(T)$ \\
		\hline
		Name & postorder & right postorder & level order & right level order \\
		\hline
		Rule & Left--Right--Root & Right--Left--Root & Left--Right--Next level & Right--Left--Next level \\
		\hline
		Stat & $\pop(T)$ & $\rpop(T)$ & $\lop(T)$ & $\rlop(T)$ \\
		\hline
	\end{tabular}
}
\vspace{0.5cm}
\caption{Eight types of tree traversal for a di-sk tree $T$ and their associated statistics for the number of initial $\oplus$-nodes.}\label{eight-tree-tra}

	\centering
\end{table}

Their investigation revealed further equidistribution relations among these traversal statistics.
They proved that
\[
\riop\sim\iop\sim\top\sim\pop\sim\rpop,
\]
and established the following equidistributions:
\[
\begin{aligned}
(\omi,\top,\rpop)&\sim(\omi,\rpop,\top),\\
(\omi,\top,\riop)&\sim(\omi,\riop,\top),\\
(\pop,\rpop)&\sim(\rpop,\pop).
\end{aligned}
\]
They also proposed the following conjecture. The main objective of this paper is to give both combinatorial proofs and algebraic proofs of three equidistributions in the conjecture.  

\begin{conj} [Fu, Lin, Wang {\cite[Conjecture~13]{comtet}}]\label{caixiang1}
 Over disk trees, the following three equidistributions hold:
 	 \begin{align}
 	 	(\omi,\riop,\rpop)&\sim(\omi,\rpop,\riop),\label{riop,rpop}\\
 	 	(\omi,\iop,\rpop)&\sim(\omi,\rpop,\iop),\label{iop,rpop}\\
 	  (\riop,\pop)&\sim(\pop,\riop).\label{riop,pop}
 	 \end{align}
\end{conj} 
The rest of this paper is organized as follows. In section 2, we obtain two involutions on di-sk trees using the classical bijection between plane trees and binary trees together with mirror reflection on plane trees, thereby providing combinatorial proofs of the three equidistributions. In section 3, we obtain a formula in closed form for the multivariate generating function for each one, thereby providing algebraic proofs of all three.

\section{Combinatorial proof}
In this section, inspired by the constructions of Li, Lin and Zhao \cite{LLZHAO}, together with those of Li and Lin \cite{mirror}, we construct two involutions on di-sk trees. Both of them are obtained by combining a classical bijection between plane trees and binary trees with the mirror reflection of plane trees, and then adapting the resulting maps to di-sk trees. The first involution directly proves the equidistribution \texorpdfstring{\eqref{iop,rpop}} b and plays a key role in proving the equidistribution \texorpdfstring{\eqref{riop,rpop}} b. The second involution proves the equidistribution \texorpdfstring{\eqref{riop,pop}} b. Its construction follows the same idea as the first, but requires an additional relabeling transformation to preserve the defining condition of di-sk trees.


\subsection{Combinatorial proofs of equidistribution \texorpdfstring{\eqref{riop,rpop}} b and \texorpdfstring{\eqref{iop,rpop}} b
}
\hspace*{\parindent}

Let us begin with some definitions.
A {\it plane tree} $T$ can be defined recursively as a finite set of vertices such that one distinguished vertex $v$ is called the {\it root} of $T$, and the remaining vertices are put into an ordered partition ($T_1, T_2, \dots, T_m$) of $m$ disjoint non-empty sets, each of which is a plane tree. So, the subtrees of each node are linearly ordered. We write these subtrees from left to right when we draw such trees. We also write the root $v$ at the top and draw an edge from $v$ to the root of each of its subtrees.
In a plane tree, nodes with the same parent are called {\it siblings}. Siblings to the left (resp. right) of a node $v$ are called {\it elder} (resp. {\it younger}) siblings of $v$.

\begin{figure}
	\begin{tikzpicture}[scale=0.3]
	\node at(35,24.6) {$0$};
	    \node at (35,23.5) {$\bullet$};
		\node at (32,20.7) {$\bullet$};   
		\node at (35,20.7) {$\bullet$};   
		\node at (38,20.7) {$\bullet$};   
		\node at (38,18.7) {$\bullet$};   
		\node at (37,16.7) {$\bullet$};   
		\node at (39,16.7) {$\bullet$};   
		\node at (37,14.7) {$\bullet$};   
		\node at (34,18.7) {$\bullet$};   
		\node at (36,18.7) {$\bullet$};   
		\draw[-] (35,20.99) to (35,23.5);   
		\draw[-] (32,20.7) to (35,23.5);    
		\draw[-] (38,20.7) to (35,23.5);    
		\draw[-] (38,20.7) to (38,19);    
		\draw[-] (38,18.5) to (39,16.97);  
		\draw[-] (38,18.5) to (37,16.97); 
		\draw[-] (37,16.5) to (37,14.7);  
		\draw[-] (35,20.5) to (36,18.95); 
		\draw[-] (35,20.5) to (34,18.95); 
		
		\node at (39,20.5) {$3$};
		\node at (36,20.5) {$2$};
		\node at (31,20.5) {$1$};
		\node at (39,18.5) {$6$};
		\node at (40,16.7) {$8$};
		\node at (36,16.7) {$7$};
		\node at (36,14.7) {$9$};
		\node at (35.3,18.5) {$5$};
		\node at (33,18.5) {$4$};

		\node at (42,19.5)
		{$\longrightarrow$};\node at (42,20.5) {$\varphi$};
		\node at (46,19.5) {$\bullet$};    
		\node at (48.5,17.5) {$\bullet$};  
		\node at (46,23.5) {$\bullet$};    
		\node at (45.5,13.5) {$\bullet$};  
		\node at (47,15.5) {$\bullet$};    
		\node at (47.5,17.5) {$\bullet$};  
		\node at (48,21.5) {$\bullet$};    
		\node at (48.5,13.5) {$\bullet$};  
		\node at (50,19.5) {$\bullet$};    
		\draw[-] (46,23.5) to (47.8,21.73);
		\draw[-] (48.2,21.37) to (50,19.5);
		\draw[-] (47.79,21.37) to (46,19.5);
		\draw[-] (46,19.5) to (47.4,17.75);
		\draw[-] (48.35,17.35) to (47.18,15.75);
		\draw[-] (46.9,15.3) to (45.5,13.5);
		\draw[-] (47.1,15.3) to (48.5,13.5);
		\draw[-] (50,19.5) to (48.67,17.73);
	
		\node at (49.5,13.1) {$8$};
		\node at (44.5,13.1) {$9$};
		\node at (48,15.3) {$7$};
		\node at (49.5,17.1) {$6$};
		\node at (46,24.5) {$1$};
		\node at (46.5,17.3) {$5$};
		\node at (45,19.3) {$4$};
		\node at (48,22.5) {$2$};
		\node at (50,20.5) {$3$};
		
	\begin{scope}[xshift=25cm]
		\node at(35,24.6) {$0$};
	    \node at (35,23.5) {$\bullet$};
		\node at (32,20.7) {$\bullet$};   
		\node at (35,20.7) {$\bullet$};   
		\node at (38,20.7) {$\bullet$};   
		\node at (38,18.7) {$\bullet$};   
		\node at (37,16.7) {$\bullet$};   
		\node at (39,16.7) {$\bullet$};   
		\node at (37,14.7) {$\bullet$};   
		\node at (34,18.7) {$\bullet$};   
		\node at (36,18.7) {$\bullet$};   
		\draw[-] (35,20.99) to (35,23.5);   
		\draw[-] (32,20.7) to (35,23.5);    
		\draw[-] (38,20.7) to (35,23.5);    
		\draw[-] (38,20.7) to (38,19);    
		\draw[-] (38,18.5) to (39,16.97);  
		\draw[-] (38,18.5) to (37,16.97); 
		\draw[-] (37,16.5) to (37,14.7);  
		\draw[-] (35,20.5) to (36,18.95); 
		\draw[-] (35,20.5) to (34,18.95); 
		
		\node at (39,20.5) {$3$};
		\node at (36,20.5) {$2$};
		\node at (31,20.5) {$1$};
		\node at (39,18.5) {$6$};
		\node at (40,16.7) {$8$};
		\node at (36,16.7) {$7$};
		\node at (36,14.7) {$9$};
		\node at (35.3,18.5) {$5$};
		\node at (33,18.5) {$4$};

		\node at (42,19.5)
		{$\longrightarrow$};\node at (42,20.5) {$\psi$};
		\node at (50,23.5) {$\bullet$};    
		\node at (50,24.5) {$3$};
	\draw[-] (50,23.5) to (48,21.5);
	\draw[-] (50,23.5) to (52,21.5);
		\node at (48,21.5) {$\bullet$};    
		\node at (48,22.5) {$2$};
		\node at (52,21.5) {$\bullet$};    
		\node at (52.5,22.3) {$6$};
	\draw[-] (48,21.5) to (46,19.5);
	\draw[-] (48,21.5) to (50,19.5);
	\draw[-] (52,21.5) to (54,19.5);
	    \node at (46,19.5) {$\bullet$};    
	    \node at (50,19.5) {$\bullet$};    
	    \node at (54,19.5) {$\bullet$};    
	    \node at (45,19.3) {$1$};
	    \node at (50,20.5) {$5$};
	    \node at (54.5,20.5) {$8$};
	\draw[-] (50,19.5) to (48,17.5);     
	\draw[-] (54,19.5) to (52,17.5);     
	    \node at (48,17.5) {$\bullet$};    
	    \node at (52,17.5) {$\bullet$};    
	    \node at (47,17.3) {$4$};
	    \node at (51,17.5) {$7$};
	\draw[-] (52,17.5) to (54,15.5);     
	    \node at (54,15.5) {$\bullet$};    
	    \node at (53.5,14.5) {$9$};
	\end{scope}
	\end{tikzpicture}
	\caption{Two natural bijections between plane trees and binary trees.}
	\label{jingdian}
\end{figure}
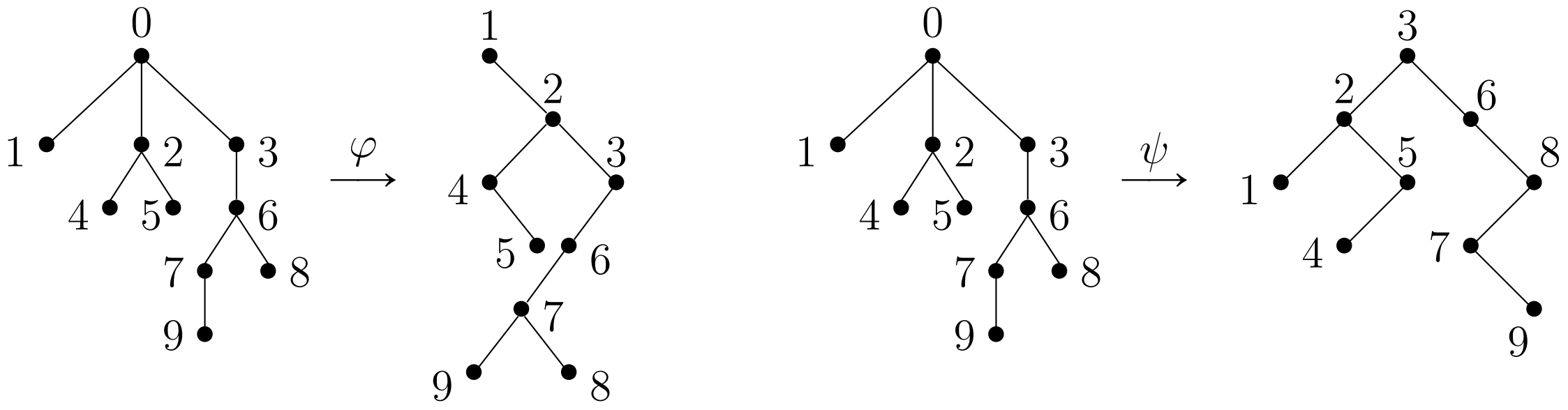

Let $\mathcal{P}_n$ be the set of all plane trees with $n$ edges. For convenience, we label the nodes of a plane tree in $\mathcal{P}_n$ with $\{0,1,\ldots,n\}$ to distinguish them and we assume that the root is labeled by $0$. 
Let $\mathcal{B}_n$ be the set of all binary trees with $n$ nodes. For a tree $T \in \mathcal{P}_n$, we define the binary tree $\varphi(T) \in \mathcal{B}_n$ by discarding the root in $T$ and requiring that for each pair of non-root nodes $(x,y)$ in $T$:
\begin{itemize}
    \item[(i)] $y$ is the left child of $x$ in $\varphi(T)$ if and only if $y$ is the leftmost child of $x$ in $T$;
    \item[(ii)] $y$ is the right child of $x$ in $\varphi(T)$ if and only if $x$ is the closest elder sibling of $y$ in $T$.
\end{itemize}
The mapping $T$ $\mapsto$ $\varphi(T)$ establishes a natural one-to-one correspondence between $\mathcal{P}_n$ and $\mathcal{B}_n$ (see \cite{Catalan}). See the left-hand part of Fig. \ref{jingdian} for an example.

Since di-sk trees are just binary trees labeled by $\oplus$ and $\ominus$ satisfying the right chain conditions, we introduce {\it di-sk plane trees} according to the above bijection.
\begin{Def}(Di-sk plane trees of the first kind)
A {\it di-sk plane tree of the first kind} is a rooted plane tree in which every non-root node is labeled by $\oplus$ and $\ominus$, and no node has the same label as its closest younger sibling.
\end{Def}

Let $\mathfrak{DP}_n$ be the set of all di-sk plane trees of the first kind with $n$ edges.
In this way, we generalize the mapping $\varphi$ to be a natural one-to-one correspondence between $\mathfrak{DT}_n$ and $\mathfrak{DP}_n$.

For a di-sk plane tree $T \in \mathfrak{DP}_n$, let $\phi(T)$ be the mirror symmetry of $T$. Clearly, the map $T$ $\mapsto$ $\phi(T)$ is an involution on $\mathfrak{DP}_n$. Now we introduce the mapping $\Phi=\varphi \circ \phi \circ \varphi^{-1}$ and here is the main result of this subsection. It establishes the equidistribution \eqref{iop,rpop} directly and in turn allows us to prove the equidistribution \eqref{riop,rpop}.
\begin{theorem} \label{dierzu}
 
The mapping $\Phi:\DT_n\to\DT_n$ is an involution
that exchanges the inorder and right postorder traversals, as well as the preorder and
right inorder traversals. Moreover, for every
$T\in\DT_n$,
\[
(\omi,\iop,\top,\riop,\rpop)(T)
=
(\omi,\rpop,\riop,\top,\iop)(\Phi(T)).
\]
\end{theorem}

\begin{proof}
For any $T \in \DT_n$, suppose $u$ is a node in $T$ and $v$ is its right child, so they have different label by the definition of di-sk tree. It is easy to see that $u$ become the right child of $v$ in $\Phi(T)$ and they still have different label. Hence, the mapping $\Phi$ is well-defined.

Since $\phi$ is an involution on $\mathfrak{DP}_n$ and leaves all
labels unchanged, $\Phi$ is an involution on $\mathfrak{DT}_n$
that preserves the statistic $\omi$. Moreover, the exchange of each
pair of traversal orders under $\Phi$ induces the corresponding
exchange of traversal statistics.
We will prove $\Phi$ changes the traversal order from inorder to right postorder first.     
For two nodes in $\Phi(T)$, we discuss the following three cases. Since the involution doesn't change the label of any node and we only care about the traversal order, we treat all nodes as $\oplus$-nodes for convenience.
\begin{itemize}
    \item[(i)] 
    If $i$ is $j$'s right child in $\Phi(T)$, then $i$ is the closest elder sibling of $j$ in $\phi \circ \varphi^{-1}(T)$, so $i$ is the closest younger sibling of $j$ in $\phi(T)$. Finally $j$ is $i$'s right child in $T$. 
    We know that $i<j$ by inorder in $T$, so in $\Phi(T)$, the right child is traversed earlier than its parent.
    \item[(ii)] If $i$ is $j$'s left child in $\Phi(T)$, then $i$ is $j$'s leftmost child in $\phi \circ \varphi^{-1}(T)$, and so becomes the rightmost child of $j$ in $\phi(T)$. Finally it is still in the left subtree $j$ in $T$.
    We find $i<j$ by inorder, so in  $\Phi(T)$, we find that the left child is traversed earlier than its parent. 
    \item[(iii)]
    If $i$ and $j$ are left and right children of a node $k$ in $\Phi(T)$,  respectively, then by the above two analyses, $i$ is in $k$'s left subtree and $k$ is $j$'s right child.
    We find $i>j$ by inorder, so the right child is traversed earlier than the left child in $\Phi(T)$. 
    \end{itemize}
    See this process in Fig. \ref{change order}. 
    
    \begin{figure}
\begin{tikzpicture}[scale=0.3]
    \node at (5,20) {$\bullet$};
    \node at (7,18) {$\bullet$};
    \node at (6,20.5) {$j$};
    \node at (7.7,17.5) {$i$};
\draw[-] (5,20) to (7,18); 
     \node at (10,19)
		{$\longrightarrow$};\node at (10.5,20) {$\varphi^{-1}$};
        
    \node at (14,18) {$\bullet$};
    \node at (18,18) {$\bullet$};
    \node at (14,17) {$j$};
    \node at (18,17) {$i$};
\draw[-,dashed] (14,18) to (16,20);
\draw[-,dashed] (16,20) to (18,18);
    \node at (21,19)
		{$\longrightarrow$};\node at (21,20) {$\phi$};

   \node at (25,18) {$\bullet$};
   \node at (29,18) {$\bullet$};
   \node at (29,17) {$j$};
   \node at (25,17) {$i$};
   \draw[-,dashed] (25,18) to (27,20);
   \draw[-,dashed] (27,20) to (29,18);
    \node at (32,19)
		{$\longrightarrow$};\node at (32,20) {$\varphi$};
        
    \node at (36,20) {$\bullet$};
    \node at (38,18) {$\bullet$};
    \node at (37,20.5) {$i$};
    \node at (39,18) {$j$};
    \draw[-] (36,20) to (38,18);

\begin{scope}[yshift=-12cm]
    \node at (3,18) {$\bullet$};
    \node at (7,18) {$\bullet$};
    \node at (5,20) {$\bullet$};
    \node at (3,17) {$i$};
    \node at (7,17) {$j$};
    \node at (5,21) {$k$};
\draw[-,dashed] (3,18) to (5,20);
\draw[-,dashed] (5,20) to (7,18);
     \node at (10,19)
		{$\longrightarrow$};\node at (10.5,20) {$\varphi^{-1}$};
  \begin{scope}[yshift=1cm]
    \node at (12,16) {$\bullet$};
    \node at (18,18) {$\bullet$};
    \node at (14,18) {$\bullet$};
    \node at (14,16) {$\dots$};
    \draw[-,dashed] (14,18) to (16,16);
    \node at (13,18) {$k$};
    \node at (12,15) {$i$};
    \node at (18,17) {$j$};
\draw[-,dashed] (12,16) to (16,20);
\draw[-,dashed] (16,20) to (18,18);
 \end{scope}      
 \node at (21,19)
		{$\longrightarrow$};\node at (21,20) {$\phi$};

\begin{scope}[yshift=1cm]             
   \node at (25,18) {$\bullet$};
   \node at (29,18) {$\bullet$};
   \node at (31,16) {$\bullet$};
   \node at (31,15) {$i$};
   \node at (30,18) {$k$};
   \node at (25,17) {$j$};
   \node at (29,16) {$\dots$};
    \draw[-,dashed] (29,18) to (27,16);
   \draw[-,dashed] (25,18) to (27,20);
   \draw[-,dashed] (27,20) to (31,16);
   \end{scope}  
   \node at (32,19)
		{$\longrightarrow$};\node at (32,20) {$\varphi$};
        

\begin{scope}[yshift=-2cm]
\node at (36,22) {$\bullet$};
\node at (36.8,22.3) {$j$};
\draw[-] (36,22) to (38,20);
    \node at (38,20) {$\bullet$};
    \node at (38.8,20.5) {$k$};
    \node at (35,18) {$\bullet$};
    \node at (36,18) {$i$};
    \draw[-] (38,20) to (36,16);
    \draw[-] (38,20) to (34,18);
    \draw[-] (36,16) to (34,18);
\end{scope}
    
 \end{scope}

 \begin{scope}[yshift=-6cm]
\node at (7,20) {$\bullet$};
    \node at (5,18) {$\bullet$};
    \node at (8,20.5) {$j$};
    \node at (5.7,17.5) {$i$};
\draw[-] (7,20) to (5,18); 
     \node at (10,19)
		{$\longrightarrow$};\node at (10.5,20) {$\varphi^{-1}$};
        
    \node at (17,20) {$\bullet$};
    \node at (15,18) {$\bullet$};
    \node at (17,18) {$\dots$};
    \node at (18,20.5) {$j$};
    \node at (14.3,17.5) {$i$};
\draw[-] (17,20) to (15,18); 
\draw[-,dashed] (17,20) to (19,18);
    \node at (21,19)
		{$\longrightarrow$};\node at (21,20) {$\phi$};

\begin{scope}[xshift=2cm]

   \node at (25,20) {$\bullet$};
    \node at (27,18) {$\bullet$};
    \node at (25,18) {$\dots$};
    \draw[-,dashed] (25,20) to (23,18);
    \node at (26,20.5) {$j$};
    \node at (27.7,17.5) {$i$};
\draw[-] (25,20) to (27,18); 
\end{scope}    
\node at (32,19)
		{$\longrightarrow$};\node at (32,20) {$\varphi$};
        
    \node at (38,20) {$\bullet$};
    \node at (38.5,20.5) {$j$};
    \node at (35,18) {$\bullet$};
    \node at (36,18) {$i$};
    \draw[-] (38,20) to (36,16);
    \draw[-] (38,20) to (34,18);
    \draw[-] (36,16) to (34,18);
 \end{scope}   
    \centering
\end{tikzpicture}
    \caption{The procedure for exchanging traversal orders.}
    \label{change order}
\end{figure}
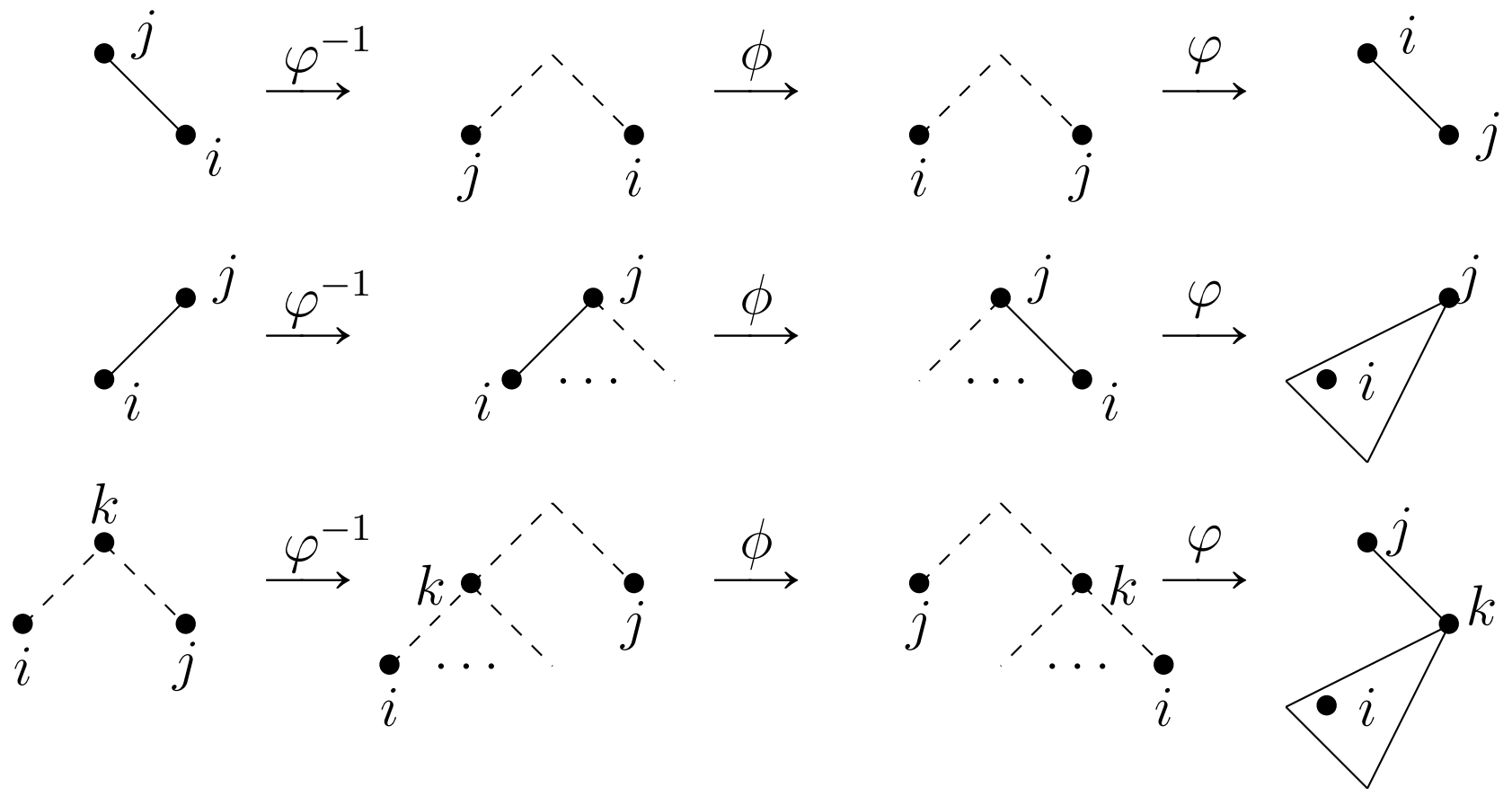

Combining the above three cases, we see that the resulting order is obtained by recursively traversing the right subtree, then the left subtree, and finally the parent, which is precisely the rule for right postorder. See Fig.~\ref{conj2ex} for an example. Similarly, $\Phi$ transforms right postorder into inorder. Therefore we get the equidistribution \eqref{iop,rpop}:
\begin{align*}
    (\omi,\iop,\rpop)\sim(\omi,\rpop,\iop).
\end{align*}
In the same way, it can be proved that $\Phi$ exchanges preorder with right inorder. The details are omitted for brevity. Therefore we give another proof of the following equidistribution:
\begin{align*}
    (\omi,\top,\riop)\sim(\omi,\riop,\top)
\end{align*}
which was proved by Fu, Lin and Wang in \cite[Theorem~8]{comtet}. 
Hence we establish the equidistribution of the two quintuples. 
\end{proof}
Actually, if we ignore the node labels, our involution $\Phi$ is a classical transformation obtained by conjugating the reflection of plane trees via the standard bijection between plane trees and binary trees. 


Recall the elementary operation \emph{reverse-complement} (denoted by $rc$)
on permutations:
\[
\pi=\pi_1\cdots\pi_n
\mapsto
\mathrm{rc}(\pi):=(n+1-\pi_n)\cdots(n+1-\pi_1).
\]
Fu, Lin, and Wang proved that $\iop\sim\riop$ by this operation composed with the bijection $\eta$. 
Note that this composed map preserves the statistics $\top$ and $\omi$ since the reverse-complement operation preserves the number of descents and reverses the order of direct sum components without changing their number, we get the following symmetry:
\begin{align*}
    (\omi,\top,\iop)\sim(\omi,\top,\riop)\sim(\omi,\riop,\top)\sim(\omi,\iop,\top).
\end{align*}
Since $(\omi,\riop,\rpop)(T)
=(\omi,\top,\iop)(\Phi(T))$, we get the following corollary and prove the equidistribution \eqref{riop,rpop}.
\begin{coro}
The triples
$(\omi,\riop,\rpop)$ and $(\omi,\rpop,\riop)$
are equidistributed over $\mathfrak{DT}_n$.
\end{coro}

\begin{figure}
	\begin{tikzpicture}[scale=0.3]
		\node at (2.5,19.5) {$\bullet$};
		\node at (4.5,21.5) {$\bullet$};
		\node at (6.5,23.5) {$\bullet$};
		\node at (2.5,15.5) {$\bullet$};
		\node at (4.5,17.5) {$\circ$};
		\node at (6.5,19.5) {$\circ$};
		\node at (8.5,21.5) {$\circ$};
		\node at (8.5,17.5) {$\bullet$};
		\node at (6.5,15.5) {$\bullet$};
		\node at (10.5,19.5) {$\bullet$};
		\draw[-] (8.5,17.5) to (6.5,15.5);
		\draw[-] (2.7,19.7) to (4.33,21.33);
		\draw[-] (4.7,21.7) to (6.33,23.33);
		\draw[-] (2.7,15.7) to (4.33,17.33);
		\draw[-] (6.7,19.7) to (8.33,21.33);
		\draw[-] (2.67,19.33) to (4.3,17.7);
		\draw[-] (6.67,23.33) to (8.3,21.7);
		\draw[-] (6.67,19.33) to (8.3,17.7);
		\draw[-] (8.67,21.33) to (10.3,19.7);
	
		\node at (2,20.5) {$1$};
		\node at (2,16.5) {$2$};
		\node at (4.5,18.7) {$3$};
		\node at (4,22.5) {$4$};
		\node at (6,24.5) {$5$};
		\node at (6.5,20.7) {$6$};
		\node at (9,18.5) {$8$};
		\node at (9,22.5) {$9$};
		\node at (11,20.5) {$10$};
		\node at (6.5,14.5) {$7$};
		
		\node at (13.9,19.5)
		{$\longrightarrow$};\node at (14.5,20.5) {$\varphi^{-1}$};
		
		\node at (6.5,11) {$T$};
		\node at (12.5,9) {$(\omi,\iop,\top,\riop,\rpop)(T)=(3,2,3,1,3)$};
		
		\node at(21,24.3) {$0$};
		\node at (18,20.7) {$\bullet$};   
		\node at (21,20.7) {$\circ$};     
		\node at (24,20.7) {$\bullet$};    
		\node at (18,18.7) {$\bullet$};     
		\node at (17,16.7) {$\bullet$};   
		\node at (19,16.7) {$\circ$};     
		\node at (19,14.7) {$\bullet$};   
		\node at (20,18.7) {$\circ$};     
		\node at (22,18.7) {$\bullet$};   
		\node at (22,16.7) {$\bullet$};
		\draw[-] (22,18.7) to (22,16.7);
		\draw[-] (21,20.99) to (21,23.5);   
		\draw[-] (18,20.7) to (21,23.5);    
		\draw[-] (24,20.7) to (21,23.5);    
		\draw[-] (18,20.7) to (18,19);    
		\draw[-] (18,18.5) to (17,16.7);  
		\draw[-] (18,18.5) to (19,16.97); 
		\draw[-] (19,16.5) to (19,14.7);  
		\draw[-] (21,20.5) to (20,18.95); 
		\draw[-] (21,20.5) to (22,18.95); 
		
		\node at (17,20.5) {$5$};
		\node at (22,20.5) {$9$};
		\node at (25,20.5) {$10$};
		\node at (17,18.7) {$4$};
		\node at (16,16.7) {$1$};
		\node at (20,16.7) {$3$};
		\node at (20,14.7) {$2$};
		\node at (21,18.5) {$6$};
		\node at (23,18.5) {$8$};
		\node at (23,16.5) {$7$};
		
		\node at (28,19.5)
		{$\longrightarrow$};\node at (28,20.5) {$\phi$};
		
		\node at(35,24.3) {$0$};
		\node at (32,20.7) {$\bullet$};   
		\node at (35,20.7) {$\circ$};     
		\node at (38,20.7) {$\bullet$};   
		\node at (38,18.7) {$\bullet$};     
		\node at (37,16.7) {$\circ$};   
		\node at (39,16.7) {$\bullet$};     
		\node at (37,14.7) {$\bullet$};   
		\node at (34,18.7) {$\bullet$};     
		\node at (36,18.7) {$\circ$};   
		\node at (34,16.7) {$\bullet$};
		\draw[-] (34,18.7) to (34,16.7);
		\draw[-] (35,20.99) to (35,23.5);   
		\draw[-] (32,20.7) to (35,23.5);    
		\draw[-] (38,20.7) to (35,23.5);    
		\draw[-] (38,20.7) to (38,19);    
		\draw[-] (38,18.5) to (39,16.97);  
		\draw[-] (38,18.5) to (37,16.97); 
		\draw[-] (37,16.5) to (37,14.7);  
		\draw[-] (35,20.5) to (36,18.95); 
		\draw[-] (35,20.5) to (34,18.95); 
		
		\node at (39,20.5) {$5$};
		\node at (36,20.5) {$9$};
		\node at (31,20.5) {$10$};
		\node at (39,18.5) {$4$};
		\node at (40,16.7) {$1$};
		\node at (36,16.7) {$3$};
		\node at (36,14.7) {$2$};
		\node at (35.3,18.5) {$6$};
		\node at (33,18.5) {$8$};
		\node at (33,16.5) {$7$};

		\node at (42,19.5)
		{$\longrightarrow$};\node at (42,20.5) {$\varphi$};
		\node at (46,19.5) {$\bullet$};    
		\node at (44.5,17.5) {$\bullet$};
		\node at (48.5,17.5) {$\bullet$};    
		\node at (46,23.5) {$\bullet$};    
		\node at (45.5,13.5) {$\bullet$};  
		\node at (47,15.5) {$\circ$};      
		\node at (47.5,17.5) {$\circ$};    
		\node at (48,21.5) {$\circ$};      
		\node at (48.5,13.5) {$\bullet$};  
		\node at (50,19.5) {$\bullet$};    
		\draw[-] (46,19.5) to (44.5,17.5);
		\draw[-] (46,23.5) to (47.8,21.73);
		\draw[-] (48.2,21.37) to (50,19.5);
		\draw[-] (47.79,21.37) to (46,19.5);
		\draw[-] (46,19.5) to (47.4,17.75);
		\draw[-] (48.35,17.35) to (47.18,15.75);
		\draw[-] (46.9,15.3) to (45.5,13.5);
		\draw[-] (47.1,15.3) to (48.5,13.5);
		\draw[-] (50,19.5) to (48.67,17.73);
	
		\node at (49.5,13.1) {$1$};
		\node at (44.5,13.1) {$2$};
		\node at (48,15.3) {$3$};
		\node at (49.5,17.1) {$4$};
		\node at (46,24.5) {$10$};
		\node at (46.5,17.3) {$6$};
		\node at (45,19.6) {$8$};
		\node at (48,22.5) {$9$};
		\node at (50,20.5) {$5$};
		\node at (44,16.5) {$7$};
		
		\node at (48,11) {$\Phi(T)$};
		\node at (42,9) {$(\omi, \iop,\top,\riop,\rpop)(\Phi(T))=(3,3,1,3,2)$};
			\end{tikzpicture}
 	\caption{An example of the involution $\Phi$ illustrating the exchange from inorder to right postorder as a representative case.} 
	\label{conj2ex}
\end{figure}

\subsection{Combinatorial proof of equidistribution \texorpdfstring{\eqref{riop,pop}} b
}
 \hspace*{\parindent}

In this subsection, we make some changes based on the involution $\Phi$.  
For a tree $T \in \mathcal{P}_n$, we can also define the binary tree $\psi(T) \in \mathcal{B}_n$ by discarding the root in $T$ and requiring that for each pair of non-root nodes $(x,y)$ in $T$:
\begin{itemize}
    \item[(i)] $y$ is the right child of $x$ in $\psi(T)$ if and only if $y$ is the rightmost child of $x$ in $T$;
    \item[(ii)] $y$ is the left child of $x$ in $\psi(T)$ if and only if $y$ is the closest elder sibling of $x$ in $T$.
\end{itemize}
The mapping $T$ $\mapsto$ $\psi(T)$ establishes a natural one-to-one correspondence between $\mathcal{P}_n$ and $\mathcal{B}_n$ (see \cite{Catalan}). 
See the right-hand part of Fig. \ref{jingdian} for an example. 
We can also give a definition of {\it di-sk plane trees of the second kind} according to this process. 
\begin{Def}(Di-sk plane trees of the second kind)
A {\it di-sk plane tree of the second kind} is a rooted plane tree in which every non-root node is labeled by $\oplus$ and $\ominus$, and no node has the same label as its rightmost child.
\end{Def}
Let $\mathfrak{DP_n}'$ be the set of all di-sk plane trees of the second kind with $n$ edges and we still let $\phi$ be the mirror symmetry on $\mathfrak{DP_n}'$. 
If $T\in\DT_n$, no node of $\psi^{-1}(T)$ has the same label as its rightmost child. This property, however, may not be preserved in $\phi \circ \psi^{-1}(T)$, Consequently, some nodes in $\psi \circ \phi \circ \psi^{-1}(T)$ may have the same label as their right child.

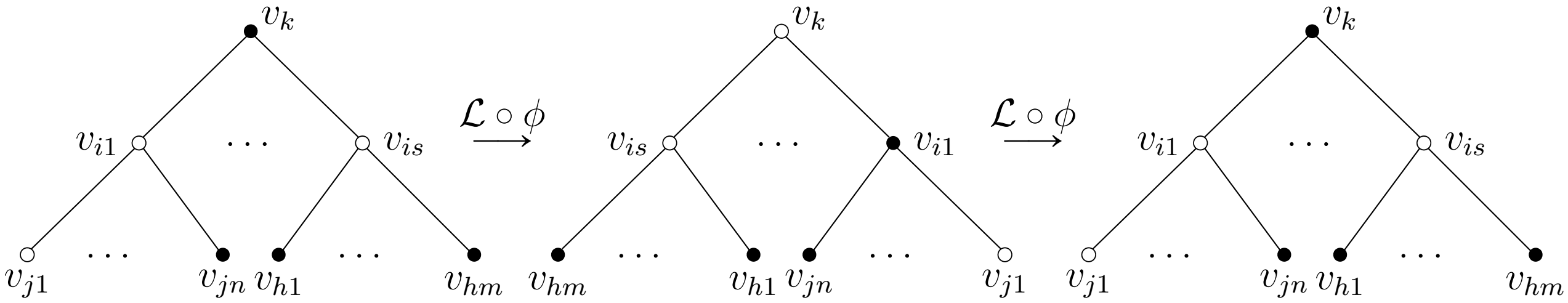
\begin{figure}[htbp]
	\begin{tikzpicture}[scale=0.3]
	\node at (8,54) {$\bullet$};
	\node at (9,54.5) {$v_k$};
    \node at (4,50) {$\circ$};
    \node at (2.5,50) {$v_{i1}$};
    \node at (12,50) {$\circ$};
    \node at (13.5,50) {$v_{is}$};
    \node at (0,46) {$\circ$};
    \node at (0,45) {$v_{j1}$};
    \node at (7,46) {$\bullet$};
    \node at (7,45) {$v_{jn}$};
    \node at (9,46) {$\bullet$};
    \node at (9,45) {$v_{h1}$};
    \node at (16,46) {$\bullet$};
    \node at (16,45) {$v_{hm}$};
    \node at (8,50) {$\dots$};
    \node at (3,46) {$\dots$};
    \node at (12,46) {$\dots$};
  \draw[-] (4.15,50.25) to (8,54);
  \draw[-] (11.85,50.25) to (8,54);
  \draw[-] (3.85,49.85) to (0.15,46.25);
  \draw[-] (4.15,49.85) to (7,46);
  \draw[-] (11.85,49.85) to (9,46);
  \draw[-] (12.15,49.85) to (16,46);
   
   \node at (17,50)
		{$\longrightarrow$};\node at (17,51) {$\mathcal{L} \circ \phi$};
		
		\begin{scope}[xshift=19cm]
		\node at (8,54) {$\circ$};
	\node at (9,54.5) {$v_k$};
    \node at (4,50) {$\circ$};
    \node at (2.5,50) {$v_{is}$};
    \node at (12,50) {$\bullet$};
    \node at (13.5,50) {$v_{i1}$};
    \node at (0,46) {$\bullet$};
    \node at (0,45) {$v_{hm}$};
    \node at (7,46) {$\bullet$};
    \node at (7,45) {$v_{h1}$};
    \node at (9,46) {$\bullet$};
    \node at (9,45) {$v_{jn}$};
    \node at (16,46) {$\circ$};
    \node at (16,45) {$v_{j1}$};
    \node at (8,50) {$\dots$};
    \node at (3,46) {$\dots$};
    \node at (12,46) {$\dots$};
  \draw[-] (4.15,50.25) to (7.85,53.85);
  \draw[-] (11.85,50.25) to (8.15,53.85);
  \draw[-] (3.85,49.85) to (0.15,46.25);
  \draw[-] (4.15,49.85) to (7,46);
  \draw[-] (11.85,49.85) to (9,46);
  \draw[-] (12.15,49.85) to (15.85,46.25);
  
  \node at (17,50)
		{$\longrightarrow$};\node at (17,51) {$\mathcal{L} \circ \phi$};
		\end{scope}
		
	\begin{scope}[xshift=38cm]
	\node at (8,54) {$\bullet$};
	\node at (9,54.5) {$v_k$};
    \node at (4,50) {$\circ$};
    \node at (2.5,50) {$v_{i1}$};
    \node at (12,50) {$\circ$};
    \node at (13.5,50) {$v_{is}$};
    \node at (0,46) {$\circ$};
    \node at (0,45) {$v_{j1}$};
    \node at (7,46) {$\bullet$};
    \node at (7,45) {$v_{jn}$};
    \node at (9,46) {$\bullet$};
    \node at (9,45) {$v_{h1}$};
    \node at (16,46) {$\bullet$};
    \node at (16,45) {$v_{hm}$};
    \node at (8,50) {$\dots$};
    \node at (3,46) {$\dots$};
    \node at (12,46) {$\dots$};
  \draw[-] (4.15,50.25) to (8,54);
  \draw[-] (11.85,50.25) to (8,54);
  \draw[-] (3.85,49.85) to (0.15,46.25);
  \draw[-] (4.15,49.85) to (7,46);
  \draw[-] (11.85,49.85) to (9,46);
  \draw[-] (12.15,49.85) to (16,46);
	\end{scope}

			\end{tikzpicture}
 	\caption{The process of $\mathcal{L} \circ \phi$.}
	\label{conj3}
\end{figure}

\begin{figure}[htbp]
	\begin{tikzpicture}[scale=0.3] 
	\begin{scope}[xshift=-10cm]
		\node at (4.5,23.5) {$\bullet$};
		\node at (4.5,24.4) {$8$};
	\draw[-] (4.5,23.5) to (2.25,21.2);
	\draw[-] (4.5,23.5) to (6.75,21.2);
	    \node at (2,21) {$\circ$};
	    \node at (1.7,22) {$11$};
		\node at (7,21) {$\circ$};
		\node at (8,22) {$4$};
	\draw[-] (1.8,20.9) to (0,19);
	\draw[-] (2.2,20.9) to (3.75,19.15);
	\draw[-] (6.85,20.85) to (5.25,19.15);
	\draw[-] (7.19,20.85) to (9,19);
		\node at (0,19) {$\bullet$};
		\node at (-1,19) {$16$};
		\node at (9,19) {$\bullet$};
		\node at (10,19) {$1$};
		\node at (4,19) {$\bullet$};
		\node at (3.1,19) {$9$};
		\node at (5,19) {$\circ$};
		\node at (5.9,19) {$7$};
	\draw[-] (0,19) to (1.35,17.25);
	\draw[-] (3.85,18.85) to (2.7,17.2);
	\draw[-] (5.15,18.85) to (6.5,17);
	\draw[-] (9,19) to (7.7,17.25);
		\node at (1.5,17) {$\circ$};
		\node at (0.5,17) {$13$};
		\node at (2.5,17) {$\circ$};
		\node at (3.5,16.8) {$10$};
		\node at (6.5,17) {$\bullet$};
		\node at (5.5,17) {$5$};
		\node at (7.5,17) {$\circ$};
		\node at (7,16.5) {$3$};
	\draw[-] (1.35,16.85) to (0.15,15.25);
	\draw[-] (1.65,16.85) to (3,15);
	\draw[-] (6.5,17) to (5.15,15.25);
	\draw[-] (7.65,16.85) to (9,15);
		\node at (0,15) {$\circ$};
		\node at (-1,15) {$15$};
		\node at (3,15) {$\bullet$};
		\node at (3.5,14.3) {$12$};
		\node at (5,15) {$\circ$};
		\node at (5.5,14.3) {$6$};
		\node at (9,15) {$\bullet$};
		\node at (10,15) {$2$};
	\draw[-] (0.15,14.85) to (1.5,13);
		\node at (1.5,13) {$\bullet$};
		\node at (1.5,12) {$14$};

		\node at (12.9,19.5)
		{$\longrightarrow$};\node at (13.5,20.5) {$\psi^{-1}$};
	
		\node at (5.5,10) {$T$};
		\node at (5.5,8) {$(\riop,\pop)(T)=(2,1)$};
		\end{scope}
		
		\begin{scope}[xshift=-9cm]
		\node at(22,24.6) {$0$};
	\draw[-] (22,24) to (18,21.5);
	\draw[-] (22,24) to (22,21.75);
	\draw[-] (22,24) to (26,21.5);
		\node at (18,21.5) {$\bullet$}; 
	    \node at (19.3,21.5) {$16$};
		\node at (22,21.5) {$\circ$}; 
		\node at (23,21.5) {$11$};
		\node at (26,21.5) {$\bullet$}; 
		\node at (26.8,21.5) {$8$};
	\draw[-] (18,21.5) to (16.6,19.25);
	\draw[-] (18,21.5) to (19.4,19.25);
	\draw[-] (21.9,21.27) to (20.6,19.25);
	\draw[-] (22.1,21.27) to (23.4,19.25);
	\draw[-] (26,21.5) to (24.6,19.25);
	\draw[-] (26,21.5) to (27.4,19.25);
	    \node at (16.5,19) {$\circ$};
	    \node at (15.3,18.5) {$15$};
	    \node at (19.5,19) {$\circ$};
	    \node at (18.3,18.3) {$13$};
	    \node at (20.5,19) {$\circ$};
	    \node at (21,18) {$10$};
	    \node at (23.5,19) {$\bullet$};
	    \node at (22.6,18.7) {$9$};
	    \node at (24.5,19) {$\circ$};
	    \node at (25.3,19) {$7$};
	    \node at (27.5,19) {$\circ$};
	    \node at (28.3,18.7) {$4$};
    \draw[-] (16.5,18.75) to (16.5,16.5);
    \draw[-] (24.4,18.78) to (23.1,16.75);
    \draw[-] (24.6,18.78) to (25.5,16.5);
    \draw[-] (27.4,18.78) to (26.6,16.75);
    \draw[-] (27.6,18.78) to (29,16.5);
    \draw[-] (19.5,18.75) to (19.5,16.5);
	    \node at (16.5,16.5) {$\bullet$};
	    \node at (15.5,16) {$14$};
	    \node at (19.5,16.5) {$\bullet$};
	    \node at (19.5,15.5) {$12$};
	    \node at (23,16.5) {$\circ$};
	    \node at (22.3,16) {$6$};
	    \node at (25.5,16.5) {$\bullet$};
	    \node at (24.8,16) {$5$};
	    \node at (26.5,16.5) {$\circ$};
	    \node at (27.2,16.2) {$3$};
	    \node at (29,16.5) {$\bullet$};
	    \node at (29.7,16.2) {$1$};
	\draw[-] (26.5,16.25) to (26.5,14);
	    \node at (26.5,14) {$\bullet$};
	    \node at (26,13.5) {$2$};

		\node at (30.5,19.5)
		{$\longrightarrow$};\node at (30.5,20.5) {$\phi$};
		\end{scope}
		
		\begin{scope}[xshift=53cm]
		\begin{scope}[xscale=-1]
		\node at(22,24.6) {$0$};
	\draw[-] (22,24) to (18,21.5);
	\draw[-] (22,24) to (22,21.79);
	\draw[-] (22,24) to (26,21.5);
		\node at (18,21.5) {$\bullet$}; 
	    \node at (19.3,21.5) {$16$};
		\node at (22,21.5) {$\circ$}; 
		\node at (23,21.5) {$11$};
		\node at (26,21.5) {$\bullet$}; 
		\node at (26.8,21.5) {$8$};
	\draw[-] (18,21.5) to (16.6,19.25);
	\draw[-] (18,21.5) to (19.4,19.25);
	\draw[-] (21.9,21.27) to (20.6,19.25);
	\draw[-] (22.1,21.27) to (23.4,19.25);
	\draw[-] (26,21.5) to (24.6,19.25);
	\draw[-] (26,21.5) to (27.4,19.25);
	    \node at (16.5,19) {$\circ$};
	    \node at (15.3,18.5) {$15$};
	    \node at (19.5,19) {$\circ$};
	    \node at (18.3,18.3) {$13$};
	    \node at (20.5,19) {$\circ$};
	    \node at (21,18) {$10$};
	    \node at (23.5,19) {$\bullet$};
	    \node at (22.6,18.7) {$9$};
	    \node at (24.5,19) {$\circ$};
	    \node at (25.3,19) {$7$};
	    \node at (27.5,19) {$\circ$};
	    \node at (28.3,18.7) {$4$};
    \draw[-] (16.5,18.75) to (16.5,16.5);
    \draw[-] (24.4,18.78) to (23.1,16.75);
    \draw[-] (24.6,18.78) to (25.5,16.5);
    \draw[-] (27.4,18.78) to (26.6,16.75);
    \draw[-] (27.6,18.78) to (29,16.5);
    \draw[-] (19.5,18.75) to (19.5,16.5);
	    \node at (16.5,16.5) {$\bullet$};
	    \node at (15.5,16) {$14$};
	    \node at (19.5,16.5) {$\bullet$};
	    \node at (19.5,15.5) {$12$};
	    \node at (23,16.5) {$\circ$};
	    \node at (22.3,16) {$6$};
	    \node at (25.5,16.5) {$\bullet$};
	    \node at (24.8,16) {$5$};
	    \node at (26.5,16.5) {$\circ$};
	    \node at (27.2,16.2) {$3$};
	    \node at (29,16.5) {$\bullet$};
	    \node at (29.7,16.2) {$1$};
	\draw[-] (26.5,16.25) to (26.5,14);
	    \node at (26.5,14) {$\bullet$};
	    \node at (26,13.5) {$2$};
	    
		\end{scope}
		\end{scope}
	
			\node at (31.5,12.5)
		{$\downarrow$};\node at (32.5,12.5) {$\mathcal{L}$};
		
		\begin{scope}[xshift=53cm,yshift=-15cm  ]
		\begin{scope}[xscale=-1]
		\node at(22,24.6) {$0$};
	\draw[-] (22,24) to (18,21.5);
	\draw[-] (22,24) to (22,21.75);
	\draw[-] (22,24) to (26,21.8);
		\node at (18,21.5) {$\bullet$}; 
	    \node at (19.3,21.5) {$16$};
		\node at (22,21.5) {$\bullet$}; 
		\node at (23,21.5) {$11$};
		\node at (26,21.5) {$\circ$}; 
		\node at (26.8,21.5) {$8$};
	\draw[-] (18,21.5) to (16.6,19.25);
	\draw[-] (18,21.5) to (19.4,19.25);
	\draw[-] (21.9,21.27) to (20.6,19.25);
	\draw[-] (22.1,21.27) to (23.4,19.25);
	\draw[-] (25.85,21.3) to (24.6,19.25);
	\draw[-] (26.15,21.3) to (27.4,19.25);
	    \node at (16.5,19) {$\circ$};
	    \node at (15.3,18.5) {$15$};
	    \node at (19.5,19) {$\circ$};
	    \node at (18.3,18.3) {$13$};
	    \node at (20.5,19) {$\circ$};
	    \node at (21,18) {$10$};
	    \node at (23.5,19) {$\bullet$};
	    \node at (22.6,18.7) {$9$};
	    \node at (24.5,19) {$\bullet$};
	    \node at (25.3,19) {$7$};
	    \node at (27.5,19) {$\bullet$};
	    \node at (28.3,18.7) {$4$};
    \draw[-] (16.5,18.75) to (16.5,16.5);
    \draw[-] (24.5,19) to (23.1,16.75);
    \draw[-] (24.5,19) to (25.5,16.5);
    \draw[-] (27.4,18.78) to (26.6,16.75);
    \draw[-] (27.6,18.78) to (29,16.5);
    \draw[-] (19.5,18.75) to (19.5,16.5);
	    \node at (16.5,16.5) {$\bullet$};
	    \node at (15.5,16) {$14$};
	    \node at (19.5,16.5) {$\bullet$};
	    \node at (19.5,15.5) {$12$};
	    \node at (23,16.5) {$\circ$};
	    \node at (22.3,16) {$6$};
	    \node at (25.5,16.5) {$\bullet$};
	    \node at (24.8,16) {$5$};
	    \node at (26.5,16.5) {$\circ$};
	    \node at (27.2,16.2) {$3$};
	    \node at (29,16.5) {$\bullet$};
	    \node at (29.7,16.2) {$1$};
	\draw[-] (26.5,16.25) to (26.5,14);
	    \node at (26.5,14) {$\bullet$};
	    \node at (26,13.5) {$2$};
	    
		\end{scope}
		\end{scope}
		
		\node at (21.5,4.5)
		{$\longleftarrow$};\node at (21.5,5.5) {$\psi$};
		
		\node at (13.5,8.5) {$\bullet$};
		\node at (13.5,9.5) {$16$};
	\draw[-] (13.5,8.5) to (11,6);
	\draw[-] (13.5,8.5) to (15.85,6.25);
		\node at (11,6) {$\bullet$};
		\node at (10.5,7) {$11$};
		\node at (16,6) {$\circ$};
		\node at (16.5,7) {$15$};
	\draw[-] (11,6) to (9.15,4.25);
	\draw[-] (11,6) to (12.85,4.25);
	\draw[-] (15.85,5.85) to (14.15,4.25);
	\draw[-] (16.15,5.85) to (18,4);
		\node at (9,4) {$\circ$};
		\node at (8.3,4.7) {$8$};
		\node at (13,4) {$\circ$};
		\node at (11.8,3.9) {$10$};
		\node at (14,4) {$\circ$};
		\node at (15.2,3.9) {$13$};
		\node at (18,4) {$\bullet$};
		\node at (18,3) {$14$};
	\draw[-] (9.15,3.85) to (10.5,2);
	\draw[-] (12.85,3.85) to (11.65,2.25);
	\draw[-] (14.15,3.85) to (15.5,2);
		\node at (10.5,2) {$\bullet$};
		\node at (9.5,2) {$7$};
		\node at (11.5,2) {$\bullet$};
		\node at (12.5,2) {$9$};
		\node at (15.5,2) {$\bullet$};
		\node at (15.5,1) {$12$};
	\begin {scope}[xshift=2cm,yshift=0.5cm]
	\draw[-] (8.5,1.5) to (6.5,-0.5);
	\draw[-] (8.5,1.5) to (10.35,-0.25);
		\node at (6.5,-0.5) {$\bullet$};
		\node at (5.5,-0.5) {$4$};
		\node at (10.5,-0.5) {$\circ$};
		\node at (11.5,-0.5) {$6$};
	\draw[-] (6.5,-0.5) to (7.85,-2.75);
	\draw[-] (10.35,-0.7) to (9,-3);
		\node at (8,-3) {$\circ$};
		\node at (7,-3) {$3$};
		\node at (9,-3) {$\bullet$};
		\node at (10,-3.2) {$5$};
	\draw[-] (7.85,-3.15) to (6.5,-5.5);
	\draw[-] (8.15,-3.15) to (9.5,-5.5);
		\node at (6.5,-5.5) {$\bullet$};
		\node at (5.7,-6) {$1$};
		\node at (9.5,-5.5) {$\bullet$};
		\node at (10.3,-6) {$2$};
		\end {scope}
		
	\node at (13,-9) {$\Psi(T)$};
	\node at (13,-11) {$(\riop,\pop)((\Psi(T))=(1,2)$};
		
			\end{tikzpicture}
	\caption{An example of $\Psi$.}
	\label{conj3ex}
\end{figure}
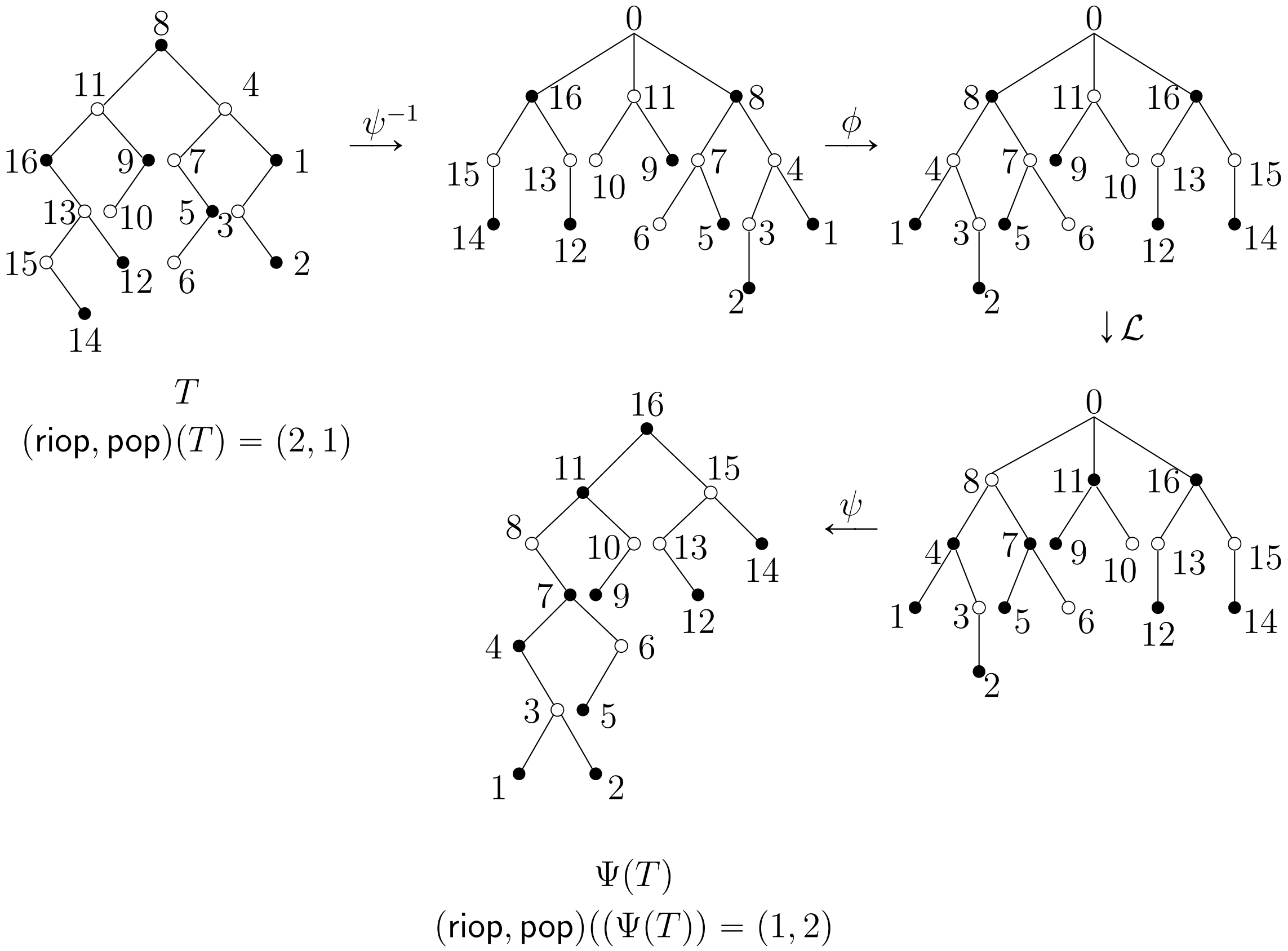

To preserve the definitions of di-sk plane trees and di-sk trees, we introduce a transformation $\mathcal{L}$ on $\phi \circ \psi^{-1}(T)$: 
processing the labels of nodes from bottom to top, so that each right child is processed before its parent. Whenever the label of a node $v$ is the same as the current label of its right child, we change the label of $v$. For example, in the first step of Fig. \ref{conj3}, the mirror reflection $\phi$ makes $v_{j_1}$ the right child of $v_{i_1}$. Since they have the same label, we change the label of $v_{i_1}$ to $\oplus$. Consequently, $v_{i_1}$ and $v_k$ now have the same label, so we also change the label of $v_k$. 
Now it is ready to introduce the mapping $\Psi=\psi \circ \mathcal{L} \circ  \phi \circ \psi^{-1}$. See Fig.~\ref{conj3ex} as an example of $\Psi$.
We will prove it is an involution and it switches the two statistics ``$\riop$'' and ``$\pop$''. 

\begin{theorem}
    The mapping $\Psi$: $\DT_n$ $\mapsto$ $\DT_n$ is an involution that exchanges the right inorder and postorder traversals. Moreover, for every
$T\in\DT_n$,
    \begin{equation*}
    (\riop,\pop)(T)=(\pop,\riop)(\Psi(T))
    \end{equation*} 
    for each $T \in \DT_n$.
\end{theorem}

\begin{proof}
 For a di-sk tree $T \in \DT_n$, suppose $v$ is a node in $\psi^{-1}(T)$, then its label must be different from that of its rightmost child $v_2$. Next we consider the label of its leftmost child $v_1$.
\begin{itemize}
\item[(i)]
If $v$'s label is also different from its leftmost child $v_1$, then $\mathcal{L}$ doesn't change $v$'s label in $\phi \circ \psi^{-1}(T)$ (like $v_{is}, v_{h1}, v_{hm}$ in Fig. \ref{conj3}).
\item[(ii)]
If $v$'s label is the same as its leftmost child $v_1$, then $\mathcal{L}$ changes its label to be different from $v_1$ and thus be the same as $v_2$ in $\phi \circ \psi^{-1}(T)$. In this way, $(\mathcal{L} \circ \phi)^2$ makes $v_k$ has the same label as $v_1$ again.
\end{itemize}

Since the mirror symmetry $\phi$ does not change the level of any node and $\mathcal{L}$ is performed from the bottom to the top in the order of level, $(\mathcal{L} \circ \phi)^2=id$ holds in both cases. See this process in Fig. \ref{conj3}.  As a result, $\Psi$ is an involution.

The proof that $\Psi$ can switch right inorder and postorder is similar to the last proof, we omit it for brevity. 
To show that $\Psi$ interchanges $\riop$ and $\pop$, it suffices
to establish the following property: for every node whose label is changed by $\mathcal{L}$, there exists
an $\ominus$-node of $T$ that precedes it in both right inorder and postorder traversals.
If $v_i$ and $v_j$ are $v_k$'s leftmost and rightmost child in $\psi^{-1}(T)$, respectively, then $v_j$ is the right child of $v_k$ in $T$ and $v_i$ is in the right subtree of $v_k$ in $T$. Both in right inorder and postorder, we have $i,j<k$. 
\begin{itemize}
\item[(i)]
For any such three nodes, if $v_k$'s label is different from $v_i$ in $\psi^{-1}(T)$, then $\mathcal{L}$ does not change $v_k$'s label, i.e. every node keeps its label unchanged. In this case, $\Psi$ switches the rule of two orders and so switches the two statistics.
\item[(ii)]
If there are some such three nodes, the label of $v_k$ is the same as $v_i$ and needs to be changed, then we can see that the labels of $v_i$ and $v_j$ must be different so one of them must be $\ominus$-node. In both orders $v_k$ is traversed later than $v_i$ and $v_j$. So it cannot be counted in ``$\riop$'' or ``$\pop$''.
\end{itemize}

\end{proof}

\begin{remark}
Since the triples $(\omi,\riop,\pop)$ and $(\omi,\pop,\riop)$ are not symmetric on $\mathfrak{DT}_4$, the involution exchanging $\riop$ and $\pop$ must involve relabeling. 
\end{remark}

\section{Algebraic proof}
In this section, we use generating function to prove the equidistribution following the approach in \cite[Theorem~12]{comtet}. For each equidistribution, we show that they have the same generating function. 
\subsection{Algebraic proof of equidistribution \texorpdfstring{\eqref{riop,rpop}} b }
\begin{proof}
Let us consider the generating function
	\[
	S(t, x, y; z):=1+\sum_{n\geqslant1}z^n\sum_{T\in\DT_{n+1}}t^{\omi(T)}x^{\riop(T)}
	y^{\rpop(T)}=1+S^\oplus(x, y)+S^\ominus(x,y),
	\]
where $S^\oplus(x, y)$ (resp. $S^\ominus(x,y)$) is the generating function for nonempty 
di-sk trees whose roots are $\oplus$-nodes (resp. $\ominus$-nodes). To prove the equidistribution, we only need to prove that $S(t,x,y;z)=S(t,y,x;z)$. For the sake of 
simplicity, we set $S(x,y)=S(t, x, y; z)$ and $S=S(1, 1)$.  

Let $T=(T_1, r, T_2)$ be a nonempty di-sk tree, with $r=\oplus$ or $\ominus$ being the 
label of its root, $T_1$ (resp. $T_2$) being its left (resp. right) subtree, respectively.
Then we aim to find the expressions for $S^\oplus$ and $S^\ominus$.

\begin{itemize}
	\item[(i)] If $r=\oplus$, then by the rules of right inorder and right postorder, if $T_2$ exists, then the label of its root must be $\ominus$. Thus whether $T_2$ exists or not will affect the expression.  
	
	(1) $T_2=\emptyset$. In this case,
	 the root is the first node counted in ``$\riop$''. Then we need to consider whether $T_1$ has an $\ominus$-node or not.
	
     a{)} $T_1$ is a di-sk tree (possibly empty) without any $\ominus$-node. Then every node in $T_1$ will be counted in both  ``$\riop$'' and ``$\rpop$''. Thus we have
	\[
	S^\oplus(x, y)=\frac{zxy}{1-zxy}.
	\]
	
	b{)} Otherwise, $T_1$ is a di-sk tree with at least one $\ominus$-node. Then the root cannot be counted in ``$\rpop$''. So we have
	\[
	S^\oplus(x,y)=zx\biggl({S(x, y)-\frac{1}{1-zxy}}\biggl).
	\]

   (2)  $T_2\neq\emptyset$. At this point we know the generating function for $T_2$ is $S^\ominus(x,y)$ and the root and every node in $T_1$ can be counted in neither ``$\riop$'' nor ``$\rpop$''. Thus we have
\[
	S^\oplus(x,y)=zSS^\ominus(x,y).
	\]
	
   \item[(ii)] If $r=\ominus$, then the root cannot be counted in either ``$\riop$'' or ``$\rpop$'' and every node in $T_1$ cannot be counted in ``$\riop$''. Also, the label of $T_2$ must be $\oplus$. So whether there is an $\ominus$-node in $T_2$ or not will affect the expression. Thus we need to distinguish two cases. 
   
    (1) $T_2$ is a di-sk tree (possibly empty) without any $\ominus$-node. Then every node in $T_2$ and some nodes in $T_1$ could be counted in ``$\rpop$''. Thus we have
    \[  
    S^\ominus(x,y)=\dfrac{ztS(1,y)}{1-zxy}.
    \] 

    (2) $T_2$ is a di-sk tree with at least one $\ominus$-node. Then only some nodes in $T_2$ could be counted in ``$\riop$'' and ``$\rpop$''. Thus we have
   \[
   S^\ominus(x,y)=ztS\biggl({S^\oplus(x, y)-\frac{zxy}{1-zxy}}\biggl).
   \]
\end{itemize}

Then we combine all the cases above and get a system of functional equations
\begin{equation}
	\left\{
	\begin{aligned}\label{fangchengzu}
		&S(x, y)=1+S^\oplus(x, y)+S^\ominus(x,y),\\
		&S^\oplus(x, y)=\frac{zxy}{1-zxy}+zx\biggl({S(x, y)-\frac{1}{1-zxy}}\biggl)+zSS^\ominus(x,y),\\
		&S^\ominus(x,y)=\dfrac{ztS(1,y)}{1-zxy}+ztS\biggl({S^\oplus(x, y)-\frac{zxy}{1-zxy}}\biggl).\\
	\end{aligned}
    \right.
\end{equation}

Solving this system of equations for $y=1$ (using Maple) yields
\begin{align}
	S(x,1) = -\dfrac{Stz + 1}{S^2tz^2 + Stxz^2 + xz - 1},\label{x,1}\\
	S^\oplus(x,1) =-\dfrac{z(S^2tz + Stxz + x)}{S^2tz^2 + Stxz^2 + xz - 1},\\
	S^\ominus(x,1) =-\dfrac{tzS}{S^2tz^2 + Stxz^2 + xz - 1}.
\end{align}

Following the work in \cite[Corollary~2.4]{Zeng}, the function $S$ 
satisfies the algebraic equation
\begin{equation}\label{S}
	S=tz^2S^3+tz^2S^2+(1+t)zS+1.
\end{equation}

On the other hand, following the work in \cite[Eq.~(5.4)]{Refined}, we have 
\begin{eqnarray}\label{1,y}
	S(1,y)=\dfrac{S}{1+(1-y)zS}.
\end{eqnarray}

It follows from (\ref{x,1}) and (\ref{1,y}) that
\[
S(x, 1)-S(1, x)=\dfrac{S^3tz^2+S^2tz^2+Stz+Sz-S+1}{(S^2tz^2+Stxz^2+xz-1)(Sxz-Sz-1)}=0,
\]
in view of (\ref{S}). Equivalently,
\begin{equation}
	S(x, 1)=S(1, x)=\dfrac{S}{1+(1-x)zS}.
\end{equation}

Next we substitute (\ref{1,y}) into (\ref{fangchengzu}) and solve this system of equations 
(using Maple), we get an expression for $S(x, y)$, which is a rational function in $S, t, z,
 x$ and $y$ (too complicated to be reported here). It turns out that there is a factor
\[S^3tz^2+S^2tz^2+Stz+Sz-S+1,\]
which is zero in view of (\ref{S}), in the numerator of the difference $S(x, y)-S(y, x)$.
 This proves $S(x, y)=S(y, x)$, as desired.
\end{proof}

\subsection{Algebraic proof of equidistribution \texorpdfstring{\eqref{iop,rpop}} b }
\begin{proof}
	Let us consider the generating function
	\[
	F(t, x, y; z):=1+\sum_{n\geqslant1}z^n\sum_{T\in\DT_{n+1}}t^{\omi(T)}x^{\iop(T)}y^{\rpop(T)}
	=1+F^\oplus(x, y)+F^\ominus(x,y),
	\]
where $F^\oplus(x, y)$ (resp. $F^\ominus(x,y)$) is the generating function for nonempty 
	di-sk trees whose roots are $\oplus$-nodes (resp. $\ominus$-nodes). For the sake of
	 simplicity, we set $F(x,y)=F(t, x, y; z)$ and $F=F(1, 1)$. We aim to show that $F(x,y)=F(y,x)$.
	
	Let $T=(T_1, r, T_2)$ be a nonempty di-sk tree, with $r=\oplus$ or $\ominus$ being 
	the label of its root, $T_1$ (resp. $T_2$) being its left (resp. right) subtree, 
	respectively. Then we aim to find the expressions for $F^\oplus$ and $F^\ominus$.
    \begin{itemize}
    	\item[(i)] If $r=\oplus$, then by the rule of right postorder and by the previous analysis, whether $T_2$ exists or not will affect the expression. We further distinguish two cases.

	(1) $T_2=\emptyset$. Then by the rule of inorder, we need to consider whether $T_1$ has an $\ominus$-node or not. 
	
	a{)} $T_1$ is a di-sk tree (possibly empty) without any $\ominus$-node. Then the root and every node in $T_1$ are counted in both ``$\iop$'' and ``$\rpop$''. Thus we have
	\[
	F^\oplus(x, y)=\frac{zxy}{1-zxy}.
	\]
	
	b{)} Otherwise, $T_1$ is a di-sk tree with at least one $\ominus$-node. Then the root cannot be counted in either ``$\iop$'' or ``$\rpop$''. Thus we have
	\[
	F^\oplus(x, y)=z\biggl({F(x, y)-\frac{1}{1-zxy}}\biggl).
	\]
    
	(2)  $T_2\neq\emptyset$. Then the generating function for $T_2$ is $F^\ominus(x,y)$ and only some nodes in $T_2$ are counted in ``$\rpop$''. We still need to consider whether $T_1$ has an $\ominus$-node or not.
	
	a{)} $T_1$ is a di-sk tree (possibly empty) without any $\ominus$-node. Then the root, every node in $T_1$ and some nodes in $T_2$ are counted in ``$\iop$''. Thus we have
	\[
	F^\oplus(x, y)=\frac{zx}{1-zx}F^\ominus(x, y).
	\]
	
	b{)} Otherwise, $T_1$ is a di-sk tree with at least one $\ominus$-node. Then only some nodes in $T_1$ are counted in  ``$\iop$''. Thus we have
	\[
	F^\oplus(x, y)=z(F(x, 1)-\frac{1}{1-zx})F^\ominus(1, y).
	\]
	 \item[(ii)] If $r=\ominus$, then only some nodes in $T_1$ could be counted in ``$\iop$''. Then we need to consider whether $T_2$ has an $\ominus$-node or not.
	 
	 (1) $T_2$ is a di-sk tree (possibly empty) without any $\ominus$-node, similar to the previous analysis, we have
	 \[
	F^\ominus(x, y)=ztF(x,y)\frac{1}{1-zy}.
	\]
    
	 (2) $T_2$ is a
	  di-sk tree with at least one $\ominus$-node, similar to the previous analysis, we have
	  \[
	F^\ominus(x, y)=ztF(x,1)\biggl({F^\oplus(1, y)-\frac{zy}{1-zy}}\biggl).
	\]
\end{itemize}

	Then we combine all the cases above and get a system of functional equations
	\begin{equation}
		\left\{
		\begin{aligned}\label{fangchengzu2}
			F(x, y)=&1+F^\oplus(x, y)+F^\ominus(x,y),\\
			F^\oplus(x, y)=&\frac{zxy}{1-zxy}+z\biggl({F(x, y)-\frac{1}{1-zxy}}\biggl)+
			\frac{zx}{1-zx}F^\ominus(x, y)+z(F(x, 1)-\frac{1}{1-zx})F^\ominus(1, y),\\
			F^\ominus(x,y)=&ztF(x,y)\frac{1}{1-zy}+ztF(x,1)\biggl({F^\oplus(1, y)-\frac{zy}{1-zy}}\biggl).
			\\
		\end{aligned}
		\right.
	\end{equation}

Solving this system of equations for $x=1$ (using Maple) yields
\begin{align}
	F(1, y)&=-\dfrac{F^2tz^2+Ftz^2+z-1}{F^2tyz^3+Ftyz^3-
		F^2tz^2-2Ftz^2+z^2y-zt-zy-z+1},\\
	F^\oplus(1, y)&=-\dfrac{z\{F^2(ty^2z^3-tyz^2)+Ftz(y^2z^2-2yz+1)+y^2z^2-tyz-y^2z+tz-yz+y\}}{A},\label{F+1,y}\\
	F^\ominus(1, y)&=\dfrac{zt(-1+z)}{A}\label{F-1,y},
\end{align}
where
\begin{align*}
A:=F^2ty^2z^4+Fty^2z^4-2F^2tyz^3-3Ftyz^3+F^2tz^2+y^2z^3+
2Ftz^2\\-tyz^2-y^2z^2-2yz^2+tz+2yz+z-1.
\end{align*}

Next we substitute \eqref{F+1,y} and \eqref{F-1,y} into \eqref{fangchengzu2} and solve
 this system of equations for $y=1$ (using Maple), we get
\begin{align}\label{Fx,1}
	F(x,1)=-\{F^2(tz^4-2tz^3+tz^2)+F(tz^4+-3tz^3+2tz^2)+z^3+tz-3z^2+3z-1\}/B,
\end{align}
where
\begin{align*}
	B:=(F^2txz^5-2F^2txz^4+Ftxz^5+F^2t^2z^3+F^2txz^3-F^2tz^4
	-3Ftxz^4+2F^2tz^3\\+Ft^2z^3+2Ftxz^3-Ftz^4-F^2tz^2+3Ftz^3+xz^4
	-2Ftz^2+t^2z^2\\+txz^2-3xz^3+tz^2+3xz^2-z^3-2tz-xz+3z^2-3z+1).
\end{align*}

Following the work %
in \cite[Corollary~2.4]{Zeng}, the function $F$ 
	 satisfies the algebraic equation
\begin{equation}\label{F}
	F=tz^2F^3+tz^2F^2+(1+t)zF+1.
\end{equation}

Finally we substitute \eqref{F+1,y}, \eqref{F-1,y} and \eqref{Fx,1} into \eqref{fangchengzu2}
 and solve this system of equations (using Maple), we
 get an expression for $F(x, y)$, which is a rational function in $F, t, z, x$ and $y$
  (too complicated to be reported here). It turns out that there is a factor
 \[F^3tz^2+F^2tz^2+Ftz+Fz-F+1,\]
 which is zero in view of (\ref{F}), in the numerator of the difference
  $F(x, y)-F(y, x)$. This proves $F(x, y)=F(y, x)$, as desired.
\end{proof}

\subsection{Algebraic proof of equidistribution \texorpdfstring{\eqref{riop,pop}} b }
\begin{proof}
	Let us consider the
	generating function
	\[
	G(x, y; z):=1+\sum_{n\geqslant1}z^n\sum_{T\in\DT_{n+1}}x^{\pop(T)}y^{\riop(T)}
	=1+G^\oplus(x, y)+G^\ominus(x,y),
	\]
where $G^\oplus(x, y)$ (resp. $G^\ominus(x, y)$) is the generating function for nonempty 
	di-sk trees whose roots are $\oplus$-nodes (resp. $\ominus$-nodes). For the sake of
	simplicity, we set $G(x, y)=G(x, y; z)$ and $G=G(1, 1)$. We aim to prove that $G(x, y)=G(y, x)$.   
	
	Let $T=(T_1, r, T_2)$ be a nonempty di-sk tree, with $r=\oplus$ or $\ominus$ being 
	the label of its root, $T_1$ (resp. $T_2$) being its left (resp. right) subtree, 
	respectively. Then we aim to find the expressions of $G^\oplus(x, y)$ and $G^\ominus(x, y)$.
	\begin{itemize}
		\item[(i)] If $r=\oplus$, then by the rule of right inorder and based on the previous analysis, we need to further distinguish two cases.
		
		(1) $T_2=\emptyset$. In this case,
		 the root is the first node counted in ``$\riop$''. Then we need to consider whether $T_1$ has an $\ominus$-node or not. 
		
		a{)} $T_1$ is a di-sk tree (possibly empty) without any $\ominus$-node. In this case the root and every node in $T_1$ are counted in both ``$\pop$'' and ``$\riop$''. Thus we have
		\[
		G^\oplus(x, y)=\frac{zxy}{1-zxy}.
		\]
		
		b{)} Otherwise, $T_1$ is a di-sk tree with at least one $\ominus$-node. In this case the root cannot be counted in ``$\pop$''.
		Thus we have
		\[
		G^\oplus(x, y)=zy\biggl({G(x, y)-\frac{1}{1-zxy}}\biggl).
		\]
		
		(2)  $T_2\neq\emptyset$. Then the generating function for $T_2$ is $G^\ominus(x,y)$. So the root cannot be counted in ``$\pop$''. Based on the previous analysis, we still further distinguish two cases.
		
		a{)} $T_1$ is a di-sk tree (possibly empty) without any $\ominus$-node. By a similar analysis as before, in this case, we have 
		
		\[
		G^\oplus(x, y)=\frac{z}{1-zx}G^\ominus(x, y).
		\]
		
		b{)} Otherwise, $T_1$ is a di-sk tree with at least one $\ominus$-node.
		By a similar analysis as before, in this case, we have 
		\[
		G^\oplus(x, y)=z\biggl({G(x,1)-\frac{1}{1-zx}}\biggl)G^\ominus(1, y).
		\]
		\item[(ii)] If $r=\ominus$, then only some $\oplus$-nodes in $T_2$ could be counted in ``$\riop$''. By a similar analysis as before, we further distinguish two cases.
		
		(1) $T_1$ is a di-sk tree (possibly empty) without any $\ominus$-node, then every node in $T_1$ and some nodes in $T_2$ are counted in ``$\pop$''. In this case, we have
	\[
		G^\ominus(x, y)=\frac{z}{1-zx}(1+G^\oplus(x,y)).
		\]
		
		(2) $T_1$ is a di-sk tree with at least one $\ominus$-node, then only some nodes in $T_1$ are counted in ``$\pop$''. In this case, we have 
\[
		G^\ominus(x, y)=z\biggl(G(x,1)-\frac{1}{1-zx}\biggl)\biggl(1+G^\oplus(1, y)\biggl).
		\]
	\end{itemize}
	Then we combine all the cases above and get a system of functional equations
	\begin{equation}
		\left\{
		\begin{aligned}\label{fangchengzu3}
			G(x, y)=&1+G^\oplus(x, y)+G^\ominus(x,y),\\
			G^\oplus(x, y)=&\frac{zxy}{1-zxy}+zy\biggl({G(x, y)-\frac{1}{1-zxy}}\biggl)+\frac{z}{1-zx}G^\ominus(x, y)\\&+z\biggl({G(x,1)-\frac{1}{1-zx}}\biggl)G^\ominus(1, y),\\
			G^\ominus(x,y)=&\frac{z}{1-zx}(1+G^\oplus(x,y))+z\biggl(G(x,1)-\frac{1}{1-zx}\biggl)\biggl(1+G^\oplus(1, y)\biggl).\\
		\end{aligned}
		\right.
	\end{equation}
	Solving this system of equations for $x=1$ (using Maple) yields
	\begin{align}
		G(1, y)&=-\dfrac{1}{Gz+yz-1},\\
		G^\oplus(1, y)&=-\dfrac{z(G^2z+Gyz+y)}{G^2z^2+Gyz^2+yz-1},\label{G+1,y}\\
		G^\ominus(1, y)&=-\dfrac{Gz}{G^2z^2+Gyz^2+yz-1}\label{G-1,y}.
	\end{align}
	
	Next we substitute \eqref{G+1,y} and \eqref{G-1,y} into \eqref{fangchengzu3} and solve
	this system of equations for $y=1$ (using Maple), we get
	\begin{align}\label{Gx,1}
		G(x,1)=-\dfrac{Gz^2-Gz+z^2-3z+1}{Gxz^3-Gxz^2+xz^3-2Gz^2
			-3xz^2+Gz+xz-2z^2+4z-1}.
	\end{align}
	
	Following the work in \cite[Corollary~2.4]{Zeng}, the function $G$ 
	satisfies the algebraic equation
	\begin{equation}\label{G}
		G=z^2G^3+z^2G^2+2zG+1.
	\end{equation}
	
	Finally we substitute \eqref{G+1,y}, \eqref{G-1,y} and \eqref{Gx,1} into \eqref{fangchengzu3}
	and solve this system of equations (using Maple). Then we get an expression for $G(x, y)$, which is a rational function in $G, z, x$ and $ y$
	(too complicated to be reported here). It turns out that there is a factor
	\[G^2z+Gz-G+1,\]
	which is zero in view of (\ref{G}), in the numerator of the difference
	$G(x, y)-G(y, x)$. This proves $G(x, y)=G(y, x)$, as desired.
\end{proof}



\end{sloppypar}
\end{document}